\documentclass[10pt,a4paper,twoside]{article}
\usepackage[T1]{fontenc}
\usepackage{lmodern}
\usepackage[english]{babel}
\usepackage[textwidth=156mm,textheight=242mm,headheight=14pt,headsep=6mm,
            hcentering,vcentering]{geometry}
\usepackage{amsmath,amssymb,amsthm}
\usepackage{enumitem}
\usepackage{microtype}
\usepackage{fancyhdr}
\usepackage[bookmarksnumbered,hidelinks]{hyperref}
\hypersetup{
  pdftitle={Asymptotically Optimal Difference Bases in Finite Abelian Groups},
  pdfauthor={Shitao Li, Yang Li, Gaojun Luo},
  pdfkeywords={difference basis, additive basis, finite abelian group,
               cyclic group, symmetric intersecting family, external difference family}
}
\AtBeginDocument{%
  \setlength{\abovedisplayskip}{8pt plus 2pt minus 3pt}%
  \setlength{\belowdisplayskip}{8pt plus 2pt minus 3pt}%
  \setlength{\abovedisplayshortskip}{3pt plus 2pt}%
  \setlength{\belowdisplayshortskip}{5pt plus 2pt minus 2pt}%
}
\setlist[enumerate]{leftmargin=*,itemsep=2pt,topsep=4pt,parsep=0pt}
\numberwithin{equation}{section}
\newtheorem{theorem}{Theorem}[section]
\newtheorem{lemma}[theorem]{Lemma}
\newtheorem{proposition}[theorem]{Proposition}
\newtheorem{corollary}[theorem]{Corollary}
\newtheorem{conjecture}{Conjecture}
\newtheorem{claim}{Claim}
\newtheorem{question}[theorem]{Question}
\newenvironment{claimproof}[1]
  {%
   \begin{proof}[Proof of Claim~\ref{#1}]}
  {\end{proof}}
\theoremstyle{remark}
\newtheorem{remark}{Remark}
\newcommand{\arxiv}[1]{\href{https://arxiv.org/abs/#1}{arXiv:#1}}
\newcommand{\F}{\mathbb{F}}
\newcommand{\E}{\mathbb{E}}
\newcommand{\Prob}{\mathbb{P}}
\newcommand{\eps}{\epsilon_g}
\DeclareMathOperator{\Var}{Var}

\makeatletter
\renewcommand{\@maketitle}{%
  \begin{center}
    {\LARGE\bfseries\@title\par}
    \vspace{10pt}
    {\large\begin{tabular}[t]{c}\@author\end{tabular}\par}
  \end{center}%
}
\makeatother
\title{Asymptotically Optimal Difference Bases in Finite Abelian Groups}
\author{Shitao Li\thanks{School of Internet, Anhui University, Hefei, Anhui 230039, China.
E-mail: \textsf{lishitao0216@163.com}.},~
 Yang Li\thanks{School of Physical and Mathematical Sciences, Nanyang Technological University, Singapore 637371, Singapore. E-mail:~\textsf{yanglimath@163.com}.},~
 Gaojun Luo\thanks{School of Mathematics, Nanjing University of Aeronautics and Astronautics, Nanjing, Jiangsu 211106, China. E-mail:~\textsf{gaojun\_luo@nuaa.edu.cn}.}}
\date{}

\begin{document}
\maketitle
\begin{abstract}
We prove that the minimum size of a difference basis in the cyclic group of order $n$ is asymptotic to $\sqrt n$, settling a conjecture stated by Kilian, Kipnis and Leiserson in 1989.
More generally, let $G$ be a finite abelian group of order $N$.
The least size of $A\subseteq G$ for which every $z\in G$ has at least $g$ ordered representations $z=x-y$ with $x,y\in A$ is
\[
 (1+o(1))
 \begin{cases}
  \sqrt{gN} & \text{if $g$ is even},\\
  \sqrt{gN+|G[2]|} & \text{if $g$ is odd},
 \end{cases}
\]
where $G[2]=\{z\in G:2z=0\}$.
For cyclic groups the relative error is $O(e^{-c\sqrt{\log N}})$ for an absolute constant $c>0$.
For groups of bounded exponent the corresponding minimum for ordered sums $x+y$ is $(1+o(1))\sqrt{2\lceil g/2\rceil N}$.
All estimates hold uniformly for $1\le g\le N$ as $N\to\infty$.
\end{abstract}

\begingroup\small
\par
\endgroup

\section{Introduction}\label{sec:intro}

Let $G$ be a finite abelian group of order $N$.
A subset $A\subseteq G$ is a \emph{difference basis} for $G$ if $A-A=G$.
Let $\Delta(G)$ denote the minimum cardinality of a difference basis for $G$.
In the language of design theory, we seek a smallest block whose translates cover every pair of points of $G$.
Indeed, $x$ and $y$ lie in a common translate of $A$ if and only if $x-y\in A-A$.
By counting the ordered pairs of distinct elements in a difference basis $A$, we obtain
\[
 |A|(|A|-1)\ge N-1,\;
 \Delta(G)\ge \tfrac12+\sqrt{N-\tfrac34}.
\]
Equality in the first bound holds precisely when every nonzero element has a unique representation as a difference of elements of $A$.
Such a basis is called a \emph{perfect difference set}. Equivalently, it is a difference basis that is also a \emph{Sidon set}, in which each nonzero difference occurs at most once.

\subsection{Cyclic groups}

Let $C_n$ denote the cyclic group $\mathbb Z/n\mathbb Z$.
A perfect difference set of size $u+1$ in $C_n$ can exist only if $n=u^2+u+1$.
For every prime power $u$, Singer \cite{Singer1938} labelled the points of the projective plane $\mathrm{PG}(2,u)$ by $C_n$ so that the translates of a single line are precisely the lines of the plane.
The labels on this line form a perfect difference set.
Forey, Fres\'an and Kowalski \cite[p.~6407]{ForeyFresanKowalski2024} recover this construction using generalised Jacobians.
Peluse \cite{Peluse2021} proved that the number of positive integers $u\le X$ for which $C_{u^2+u+1}$ admits a perfect difference set is asymptotic to $X/\log X$.

Together with the counting bound, Singer's construction implies that $\liminf_{n\to\infty}\Delta(C_n)/\sqrt n=1$.
The difficulty is to approach the counting bound for \emph{every} sufficiently large $n$, even when no perfect difference set exists.
Motivated by the design of cyclic shifters, Kilian, Kipnis and Leiserson formulated the following conjecture in a 1989 MIT memorandum \cite[Sections~1 and~8, pp.~3 and~24]{KilianKipnisLeiserson1990}.

\begin{conjecture}[Kilian, Kipnis and Leiserson, 1989]\label{conj:kkl}
As $n\to\infty$, $\Delta(C_n)\sim\sqrt n$.
\end{conjecture}

Kipnis restated the conjecture in his thesis \cite[Section~2.7.4, p.~52]{Kipnis1990}. The same question appears in Banakh and Gavrylkiv \cite[Problem~4.20]{BanakhGavrylkiv2019Cyclic} and Ellis, Kalai and Narayanan \cite[Question~4.2]{EllisKalaiNarayanan2020}.
Banakh and Gavrylkiv \cite[Corollaries~4.3, 4.14 and Theorem~4.12]{BanakhGavrylkiv2019Cyclic} proved $\Delta(C_n)\le3\sqrt n/2$ for all $n$, $\Delta(C_n)<2\sqrt{n/3}$ for $n\ge 2\cdot10^{15}$ and $\limsup_{n\to\infty}\Delta(C_n)/\sqrt n\le64/\sqrt{3083}$.

We prove a quantitative form of Conjecture~\ref{conj:kkl} with a prescribed minimum multiplicity.
For an integer $1\le g\le N$, let $\eta_g(G)$ denote the minimum cardinality of a \emph{$g$-difference basis}, a set $A\subseteq G$ such that each $z\in G$ has at least $g$ ordered representations $z=x-y$ with $x,y\in A$.
Thus $\eta_1(G)=\Delta(G)$ and $\eta_g(G)\ge\sqrt{gN}$ by counting. All logarithms are natural unless a base is indicated.

\begin{theorem}\label{thm:cyclic}
For every $0<c<\tfrac12\sqrt{(19/99)\log 2}$, uniformly for $1\le g\le n$,
\[
 \eta_g(C_n)=\sqrt{gn}\left(1+O_c\!\left(\exp(-c\sqrt{\log n})\right)\right)\;(n\to\infty).
\]
\end{theorem}

Let $d(M)$ denote the minimum cardinality of a set $B\subset\mathbb Z$ with $\{1,\ldots,M\}\subseteq B-B$.
For $M=\lfloor n/2\rfloor$ and $n\ge2$, the image of any such $B$ modulo $n$ is a difference basis for $C_n$, since $B-B$ also contains $-1,\ldots,-M$.
It follows that $\Delta(C_n)\le d(\lfloor n/2\rfloor)$.
R\'edei and R\'enyi \cite{RedeiRenyi1949} proved that $d(M)^2/M$ has a limit, and Leech \cite{Leech1956} showed that it exceeds $2.434$.
Thus $d(\lfloor n/2\rfloor)>1.10\sqrt n$ for large $n$, so this bound alone cannot settle Conjecture~\ref{conj:kkl}.

The cyclic group offers a choice that is lost in the integer problem.
For $0\le a<q$, two digits in $[0,q)$ whose difference is congruent to $a$ modulo $q$ have integer difference either $a$ or $a-q$.
Motivated by work on cyclic sum bases \cite{Davis2026,JiaShen2026}, we record the latter choice by a borrow.
For odd $q>1$ we can translate the digit set and choose the representing pairs so that fewer than half the digits allow an incoming borrow to affect the outgoing one.
The proportion of strings on which this dependence persists for $k$ digits is then less than $2^{-k}$.
In Section~\ref{sec:cyclic} we use this observation to change the modulus in a product of Singer constructions.

\subsection{Finite abelian groups}

Let $G[2]$ denote the kernel of the doubling map $x\mapsto 2x$ and $2G$ its image.
In a cyclic group at most one nonzero element equals its negative, whereas in $\F_2^d$ every element does.
To see how this distinction affects a $g$-difference basis, let $r_{A+\sigma B}(z)$ denote the number of pairs $(x,y)\in A\times B$ with $x+\sigma y=z$, where $A,B\subseteq G$ and $\sigma\in\{-1,1\}$.
The subscript specifies the two sets and the sign. We allow $x=y$, so $r_{A-A}(0)=|A|$ and $r_{A+\sigma A}(z)\le |A|$.

Let $\eps=2\lceil g/2\rceil-g$ denote the parity of $g$.
For $z\in G[2]\setminus\{0\}$, interchanging $x$ and $y$ pairs off the representations $z=x-y$ without fixed points.
Thus $r_{A-A}(z)\ge g+\eps$ for each such $z$ whenever $A$ is a $g$-difference basis. By summing over all nonzero differences, we obtain
\begin{equation}\label{eq:diffcount}
 |A|(|A|-1)\ge g(N-1)+\eps(|G[2]|-1).
\end{equation}
For $g=1$, Finkelstein, Kleitman and Leighton \cite{FinkelsteinKleitmanLeighton1988} proved that $\Delta(G)\le 3\sqrt N$.
Kozma and Lev \cite[Theorem~1]{KozmaLev1992} found sets $B,C$ with $B+C=G$ and $|B|+|C|\le4\sqrt{N/3}$.
Since $B\cup(-C)$ is a difference basis for $G$, it follows that $\Delta(G)\le4\sqrt{N/3}$, as observed in \cite[Remark~1.2]{LiYip2026} and \cite[proof of Theorem~F]{BarbieriEtAl2026}.
Our next theorem shows that the parity constraint in~\eqref{eq:diffcount} accounts for the entire correction to the leading term.

\begin{theorem}\label{thm:difference}
As $N=|G|\to\infty$ through finite abelian groups, uniformly for $1\le g\le N$,
\begin{equation}\label{eq:difference}
 \eta_g(G)=(1+o(1))\sqrt{gN+\eps|G[2]|}.
\end{equation}
\end{theorem}

\begin{remark}\label{rem:limits}
For a fixed odd integer $g\ge1$, the possible limits of $\eta_g(G_n)/\sqrt{|G_n|}$ as $|G_n|\to\infty$ are $\sqrt g$ and $\sqrt{g+1/m}$ for integers $m\ge1$.
Indeed, $|G_n[2]|/|G_n|=1/|2G_n|$ by the doubling map, so~\eqref{eq:difference} implies
$\eta_g(G_n)^2/|G_n|=g+1/|2G_n|+o(1)$.
Thus $\eta_g(G_n)/\sqrt{|G_n|}\to\sqrt g$ exactly when $|2G_n|\to\infty$.
If this normalised minimum tends to $L>\sqrt g$, the integers $|2G_n|$ converge to $(L^2-g)^{-1}$ and hence are eventually constant.
Conversely, $C_{2m}\times\F_2^n$ has doubling image of order $m$, while $C_n$ gives the limit $\sqrt g$.
\end{remark}

For a sum, interchanging the two entries preserves \emph{every} target.
Let $\nu_g(G)$ denote the minimum cardinality of a \emph{$g$-additive basis}, a set $A\subseteq G$ with $r_{A+A}(z)\ge g$ for all $z$.
The study of additive bases in finite groups goes back to Rohrbach \cite{Rohrbach1937}.
In the construction of Kozma and Lev, $B\cup C$ is an additive basis for $G$. This gives $\nu_1(G)\le4\sqrt{N/3}$.
For cyclic groups and groups of square order Bertram and Herzog \cite{BertramHerzog1991} obtained $\nu_1(G)<2\sqrt N$.

In a $g$-additive basis $A$, the off-diagonal representations of each $z$ come in pairs.
Thus $r_{A+A}(z)\ge g+\eps$ unless $z\in\{2x:x\in A\}$, and even there $r_{A+A}(z)\ge g$.
There are at most $|A|$ exceptional targets, so
\begin{equation}\label{eq:sumcount}
 |A|^2=\sum_{z\in G}r_{A+A}(z)\ge 2\lceil g/2\rceil N-\eps|A|.
\end{equation}
Thus $|A|\ge\sqrt{2\lceil g/2\rceil N}-\eps/2$.
We attain this bound asymptotically for groups of bounded exponent.
Recall that the exponent of $G$ is the least positive integer annihilating every element of $G$.

\begin{theorem}\label{thm:additive}
Fix an integer $P\ge2$. As $N=|G|\to\infty$ through finite abelian groups of exponent at most $P$, uniformly for $1\le g\le N$,
\begin{equation}\label{eq:sums}
 \nu_g(G)=(1+o(1))\sqrt{2\lceil g/2\rceil N}.
\end{equation}
\end{theorem}

The error in~\eqref{eq:sums} may depend on $P$. For cyclic groups and fixed $g$, the same asymptotic follows from Jia and Shen \cite[Theorem~3]{JiaShen2026}.
With $d=2$ and $\lambda=\lceil g/2\rceil$, their construction gives a set $A\subseteq C_n$ of size $(1+o(1))\sqrt{2\lambda n}$ with $\lambda$ disjoint representations of each residue as a sum of two distinct elements.
Each pair contributes two ordered representations. Thus $A$ is asymptotically optimal for sums even though $|A-A|=o(n)$.
For $g=1$ this answers Green's question \cite[Problem~33]{Green2025} for all sufficiently large moduli. See also the earlier work of Davis \cite{Davis2026}.

A much smaller set can suffice if we require multiplicity only on $A+A$.
For an odd prime $p$, Bedert \cite[Theorem~5]{Bedert2024} constructed a nonempty $A\subseteq C_p$ of size $O((\log p)^2)$ with at least two unordered representations of each $z\in A+A$.
At most one is diagonal, so $r_{A+A}(z)\ge3$ on $A+A$. By contrast, $\nu_3(C_p)\sim2\sqrt p$.
The difficulty in passing to general groups is already apparent for $G=C_4^d$.
Both $H=2G$ and $G/H$ are isomorphic to $\F_2^d$, so the usual product construction uses $\Delta(H)\Delta(G/H)\sim2\sqrt{|G|}$ points, twice the asymptotic minimum.
We avoid this loss by placing different sets in different cosets. Indeed, if $A-B=H$, then $(x+A)-(y+B)=x-y+H$.
Proposition~\ref{prop:vectors} supplies such sets for both differences and sums.
We use a covering by hyperplanes to lift disjoint pairs from a small quotient, adapting the construction of \cite{BinaryCoverings} to keep track of both orientations.
For differences we also weight the points of the quotient to account for the parity constraint in~\eqref{eq:diffcount}.
See \cite{Baud2026,Nilsson2026} for related ways of covering exceptional fibres.

Section~\ref{sec:groups} treats fixed $g$. When $g/\log N\to\infty$, Kravitz's random-set argument \cite[Section~6]{Kravitz2021} gives $\eta_g(G)\sim\sqrt{gN}$, as observed by Li and Yip \cite[Result~1.5]{LiYip2026}.
To handle arbitrarily slow growth of $g$, we use about $\sqrt g$ random translates of the sets in Lemma~\ref{lem:system}. In Section~\ref{sec:uniform} we show how to count distinct representations despite overlaps among these translates.

\subsection{Applications}

A family of subsets of $[n]=\{1,\ldots,n\}$ is \emph{symmetric} if its automorphism group acts transitively on $[n]$.
For $n\ge2$, let $k(n)$ denote the least $k\ge1$ for which there is a nonempty symmetric intersecting family of $k$-subsets of $[n]$.
Ellis, Kalai and Narayanan \cite[Question~1.6]{EllisKalaiNarayanan2020} asked whether $k(n)\sim\sqrt n$.
We relate $k(n)$ to a parameter of transitive permutation groups.
For a transitive subgroup $\Gamma\le S_n$, let $\operatorname{sep}(\Gamma)$ denote the minimum cardinality of a set $A\subseteq[n]$ meeting $\gamma A$ for every $\gamma\in\Gamma$, as in Barbieri, Lek\v{s}e, Poto\v{c}nik and Rekv\'enyi \cite[Definition~1.1]{BarbieriEtAl2026}.

\begin{corollary}[Separation in transitive groups]\label{cor:separation}
For $n\ge2$ we have
\[
 \sqrt n<k(n)
 =\min_{\Gamma\ \mathrm{transitive}}\operatorname{sep}(\Gamma)
 \le\min_{\Gamma\ \mathrm{regular}}\operatorname{sep}(\Gamma)
 \le\Delta(C_n).
\]
Both minima are over subgroups of $S_n$ and are asymptotic to $\sqrt n$ as $n\to\infty$.
\end{corollary}

\begin{proof}
Let $\Gamma\le S_n$ be transitive and take $A$ of size $\operatorname{sep}(\Gamma)$ meeting all its images.
For $\gamma$ chosen uniformly from $\Gamma$ we have $\Prob(x\in\gamma A)=|A|/n$ for each $x\in[n]$, by transitivity.
Thus $\E|A\cap\gamma A|=|A|^2/n\ge1$.
In particular $|A|\ge\sqrt n>1$. When $\gamma$ is the identity, the intersection has size $|A|>1$, so the mean is strictly greater than $1$ \cite[Proposition~2.1]{EllisKalaiNarayanan2020}.

The orbit of $A$ is intersecting, since $\gamma A\cap\delta A=\gamma(A\cap\gamma^{-1}\delta A)\ne\varnothing$ for all $\gamma,\delta\in\Gamma$.
It is symmetric because its automorphism group contains $\Gamma$. Hence $k(n)\le\operatorname{sep}(\Gamma)$.
Conversely, if $\mathcal F$ attains $k(n)$, each member meets all its images under the transitive group $\operatorname{Aut}(\mathcal F)$, so $\operatorname{sep}(\operatorname{Aut}(\mathcal F))\le k(n)$.

Every regular action is transitive. In the regular action of an abelian group $G$, we have $A\cap(A+t)\ne\varnothing$ precisely when $t\in A-A$.
Thus $\operatorname{sep}(G)=\Delta(G)$ \cite[Remark~5.1]{BarbieriEtAl2026}.
The last inequality follows by taking $G=C_n$, as in the construction of Ellis, Kalai and Narayanan \cite[Lemma~4.1]{EllisKalaiNarayanan2020}.
Both limits now follow from Theorem~\ref{thm:cyclic} with $g=1$.
\end{proof}

Corollary~\ref{cor:separation} answers the question of Ellis, Kalai and Narayanan and strengthens the two $\liminf$ statements for the minima in \cite[Theorems~C and~F]{BarbieriEtAl2026} to limits.
For an abelian group $G$ acting regularly, Theorem~\ref{thm:difference} gives $\operatorname{sep}(G)\sim\sqrt{|G|+|G[2]|}$ as $|G|\to\infty$.

We next consider powers of a fixed nontrivial finite abelian group $K$.
Since $|(K^n)[2]|/|K|^n=|2K|^{-n}$ and the exponent of $K^n$ is fixed, it follows from Theorems~\ref{thm:difference} and~\ref{thm:additive} that, for fixed $g$,
\begin{equation}\label{eq:powers}
\begin{aligned}
 \lim_{n\to\infty}\frac{\eta_g(K^n)}{|K|^{n/2}}
  &=\begin{cases}
      \sqrt g,&2K\ne\{0\},\\
      \sqrt{2\lceil g/2\rceil},&2K=\{0\},
    \end{cases}\\
 \lim_{n\to\infty}\frac{\nu_g(K^n)}{|K|^{n/2}}
  &=\sqrt{2\lceil g/2\rceil}.
\end{aligned}
\end{equation}
For each odd prime $p$, Schmutz and Tait \cite[Theorem~2]{SchmutzTait2025} proved that $\eta_g(\F_p^d)/p^{d/2}$ has limits along even and odd dimensions.
By~\eqref{eq:powers} with $K=C_p$, both limits equal $\sqrt g$, contrary to their Conjecture~1.
The same formula answers all three questions of Li and Yip \cite[Section~5]{LiYip2026}.
In their normalisation we divide both limits by $\sqrt g$, so the difference limit is $1$ precisely when $g$ is even or $2K\ne\{0\}$.
For $g=1$ this extends their Theorem~1.8 to groups such as $C_4\times C_2^2$, which is not admissible in the sense of \cite[Definition~1.7]{LiYip2026}.

For $G=\F_2^d$, the estimate $\Delta(G)\sim\sqrt{2|G|}$ recovers the radius-two case of \cite[Theorem~1.1]{BinaryCoverings}.
A binary matrix with $d$ rows has full rank and defines a code of covering radius at most two precisely when every vector in $G$ is a sum of at most two columns.
Since $x+y=x-y$ in $G$, this means that the columns together with zero form a difference basis.
By translating a minimum basis to contain zero, we obtain the minimum length $\Delta(G)-1$.
For large $d$ the radius is then exactly two, since radius at most one requires at least $2^d-1$ columns.
See also \cite[Problem~40]{Green2025} and \cite{Baud2026,Nilsson2026}.

\section{Proof of Theorem~\ref*{thm:cyclic}}\label{sec:cyclic}

The main difficulty in changing the modulus is that the two possible integer differences representing a residue behave differently.
When the modulus increases from $m$ to $m+\delta$, a difference of $t$ still represents $t$, whereas a difference of $t-m$ now represents $t+\delta$.
We shall choose $m=bH$ just below $n$ and use a separate digit of base $b$ to correct for $\delta=n-bH$.
Provided $\delta<b$, this correction can change the part of the difference above the first digit by at most one.
We shall arrange that, with very few exceptions, three consecutive values of this higher part require the same borrow.

Throughout this section we represent the elements of $C_m$ by integers in $[0,m)$, and intervals consist of their integer points.

\subsection{Borrows}

Let $q>1$ be an integer and let $B\subseteq[0,q)$ be a difference basis modulo $q$.
Here and in Lemma~\ref{lem:digits} we take differences of digit sets in $\mathbb Z$.
For each $0\le a<q$ choose $f(a)\in\{0,1\}$ such that
\[
 a-qf(a)\in B-B.
\]
We have $f(0)=0$, and setting $f(q)=1$ extends this relation to $a=q$.
In a subtraction with prescribed digit $a$, the outgoing borrow is $f(a)$ or $f(a+1)$ according as the incoming borrow is zero or one.
Thus the incoming borrow affects the next digit precisely when $f(a)\ne f(a+1)$.

\begin{lemma}\label{lem:borrow}
For odd $q > 1$, after translating $B$ modulo $q$ we can choose $f$ so that
\[
s = \#\{0 \le a < q : f(a) \ne f(a + 1)\} < q/2.
\]
\end{lemma}

\begin{proof}
Fix one ordered pair from $B$ for each residue, translate all the pairs by the same uniformly chosen element of $C_q$ and reduce their entries to $[0,q)$.
Use the resulting integer differences to define $f$.
For the pair representing $a$, the second entry is uniform in $[0,q)$ and the difference is $a-q$ precisely when this entry belongs to $[q-a,q)$.
It follows that $\Prob(f(a)=1)=a/q$ for $0\le a<q$, and the same formula holds at $a=q$ by definition.

If $f(a)\ne f(a+1)$, then at least one value is one and at least one is zero.
By the union bound, the probability of a change is at most both $(2a+1)/q$ and $2-(2a+1)/q$. Hence
\[
 \E s\le\sum_{a=0}^{q-1}\min\left(\frac{2a+1}{q},2-\frac{2a+1}{q}\right)
 =\frac{q^2+1}{2q}<\frac{q+1}{2}.
\]
Since $q$ is odd, some translate therefore has $s\le(q-1)/2$.
\end{proof}

\begin{remark}\label{rem:onechange}
For odd $q>1$, the number of changes is odd since $f(0)=0$ and $f(q)=1$.
If the only change occurs between $m$ and $m+1$, then $B-B$ contains both $[0,m]$ and $[m+1-q,0]$.
By symmetry it contains $[0,\max\{m,q-1-m\}]$, hence $[0,(q-1)/2]$.
By Leech's bound \cite{Leech1956} we would have $|B|^2\ge 2.434(q-1)/2$ for large $q$, precluding $|B|\sim\sqrt q$.
\end{remark}

The advantage of using several digits is that a change can persist only if \emph{every} digit is sensitive to its incoming borrow.
Fix $q,B,f,s$ as in Lemma~\ref{lem:borrow}.
For $k\ge1$, put $H=q^k\ge3$ and
\[
 D=\left\{\sum_{i=0}^{k-1}d_iq^i:d_i\in B\right\}\subseteq[0,H).
\]

\begin{lemma}\label{lem:digits}
There is a function $F : \{0, \dots, H\} \to \{0, 1\}$ with
\[
F(0) = 0,\;F(H) = 1,\;y - HF(y) \in D - D\;(0 \le y \le H)
\]
and precisely $s^{k}$ changes between consecutive arguments.
\end{lemma}

\begin{proof}
For $0\le y<H$, let $a_0,\ldots,a_{k-1}$ denote the base-$q$ digits of $y$, so that $y=\sum_{i=0}^{k-1}a_iq^i$.
Starting with $c_0=0$, set $c_{i+1}=f(a_i+c_i)$ and take $F(y)=c_k$.
For each $i$ we have $a_i+c_i-qc_{i+1}\in B-B$. By choosing a representing pair of digits at each position, we obtain
\[
 y+c_0-Hc_k=\sum_{i=0}^{k-1}q^i(a_i+c_i-qc_{i+1})\in D-D.
\]
In particular $F(0)=0$. We set $F(H)=1$, so that $H-HF(H)=0\in D-D$ as well.
We can compute $F(y+1)$ on the \emph{same} digits of $y$ by starting with $c_0=1$.
Indeed, each trailing digit $q-1$ of $y$ passes on a one, as $f(q)=1$, while the corresponding zero digit of $y+1$ passes on a zero.
At the first digit $a_i<q-1$ both computations use $f(a_i+1)$, and thereafter they agree.
If all digits are $q-1$, the final borrow is one, as required for $F(H)$.

It follows that $F(y)\ne F(y+1)$ precisely when the composition of the $k$ maps $c\mapsto f(a_i+c)$ takes different values at zero and one.
Each map on $\{0,1\}$ is either constant or a permutation, so this happens exactly when all $k$ maps are permutations.
There are $s$ choices for each such digit, giving $s^k$ changes in all.
\end{proof}

For instance, the difference basis $B=\{0,1,5\}$ modulo $7$ gives
$(f(0),\ldots,f(7))=(0,0,1,1,0,0,1,1)$.
Digits $1$ and $5$ preserve the incoming borrow and digit $3$ reverses it.
All three give permutations, so $F$ changes at exactly $3^2$ of the $7^2$ positions when $k=2$.

\subsection{Changing the modulus}

We now group the residues modulo $n$ into blocks of length $b$.
Each change of $F$ will affect at most two neighbouring blocks.
To cover the exceptional blocks efficiently we use the same set of subtrahends for all of them.
This gives a bound proportional to the square root of the number of blocks.

\begin{lemma}\label{lem:intervals}
Let $g,b,n$ be positive integers. Suppose $r$ intervals $u+[0,b)$ are specified modulo $n$, where $b\ge gr$ and $n\ge 2b$.
There is a set of at most $5\sqrt{grb}$ residues that represents every element in their union at least $g$ times as a difference.
\end{lemma}

\begin{proof}
We may assume $r\ge1$.
Set $w=\lceil\sqrt{rb/g}\rceil$ and take the union of $[0,gw)$ with the $r$ progressions
\[
 \{u+jw:0\le j<\lceil b/w\rceil+g\},
\]
one for each left endpoint $u$.
For $0\le x<b$ we have
\[
 u+x=(u+jw)-(jw-x)\;\text{ for }\;j=\lceil x/w\rceil,\ldots,\lceil x/w\rceil+g-1.
\]
Here $j\le\lceil b/w\rceil+g-1$ and $0\le jw-x<gw$.
The second entries remain distinct modulo $n$ since $gw\le\sqrt{grb}+g\le2b\le n$.
The size of the union is at most
\[
 gw+r(\lceil b/w\rceil+g)\le2\sqrt{grb}+g+r+rg\le5\sqrt{grb},
\]
where the last inequality follows from $g,r\le gr\le\sqrt{grb}$.
\end{proof}

We are ready to combine $D$ with a $g$-difference basis for the low digit.
For the cyclic case we need only the following proposition with $K$ trivial.
We include an auxiliary factor $K$ in the low digit so that we can also handle groups of bounded rank in Corollary~\ref{cor:rank}.

\begin{proposition}\label{prop:modulus}
Let $K$ be a finite abelian group and let $H,D,F$ be as in Lemma~\ref{lem:digits}. Suppose that
\[
n = bH + \delta,\;0 \le \delta < b.
\]
If $C$ is a $g$-difference basis of $K \times C_b$ and $b\ge g(3+2s^k)$, then
\begin{equation}\label{eq:modulus}
\eta_{g}(K \times C_{n}) \le |C||D| + 5|K|\sqrt{g(3 + 2s^{k})b}.
\end{equation}
\end{proposition}

\begin{proof}
Represent the second coordinates of $C$ in $[0,b)$ and put
\[
 A=\{(v,c+bd):(v,c)\in C,\;d\in D\}\subseteq K\times C_n.
\]
Since $0\le c+bd<bH\le n$, each point determines $c$ and $d$ uniquely, so $|A|=|C||D|$.
Fix a target $(z,t)\in K\times C_n$, where $0\le t<n$ and $t=by+x$ with $0\le x<b$.
Suppose first that
\[
 1\le y\le H-2,\;F(y-1)=F(y)=F(y+1).
\]
To represent $t$ modulo $n$, we seek the integer difference
\[
 t-nF(y)=b\bigl(y-HF(y)\bigr)+x-\delta F(y).
\]
Accordingly, choose $g$ distinct ordered pairs in $C$ with difference $(z,x-\delta F(y))$ in $K\times C_b$.
For any one of these pairs let $r$ be the integer difference of the low digits.
As $r$ and $x-\delta F(y)$ both lie in $(-b,b)$ and agree modulo $b$, we have
\[
 x-\delta F(y)=r+jb,\;j\in\{-1,0,1\}.
\]
By our assumption on $y$ we have $F(y+j)=F(y)$, whence
\[
 t-nF(y)=r+b\bigl(y+j-HF(y+j)\bigr).
\]
The term in parentheses lies in $D-D$ by Lemma~\ref{lem:digits}, so we may choose the two high parts accordingly.
This gives $g$ distinct pairs in $A$, as the low digits and the $K$-coordinates recover the chosen pairs in $C$.

For an interior index $1\le y\le H-2$, the condition on $F$ can fail only if $y$ is an endpoint of one of its $s^k$ changes.
Together with $0,H-1$ and the possible partial block $H$, this leaves at most $3+2s^k$ blocks. Extend the partial block, if present, to an interval of length $b$ modulo $n$.
Since $b\ge g(3+2s^k)$ and $n\ge bH\ge3b$, Lemma~\ref{lem:intervals} gives a set $P$ of at most $5\sqrt{g(3+2s^k)b}$ residues representing each difference in these intervals at least $g$ times.
We need only adjoin $K\times P$ to $A$, since any pair $p,p'\in P$ with $p-p'=t$ gives the pair $((z,p),(0,p'))$ for $(z,t)$.
\end{proof}

We use Singer's construction \cite{Singer1938} for both the low and the high digits in~\eqref{eq:modulus}.
Each extra high digit reduces the bound $(3+2s^k)/H$ for the proportion of exceptional blocks but increases the relative cost of the product.
Once we balance these two effects, we need a prime in a short interval to obtain $bH\le n<b(H+1)$.

\begin{proof}[Proof of Theorem~\ref{thm:cyclic}]
Fix $c$ as in the theorem.
For $g\ge\exp(4c\sqrt{\log n})$, Lemma~\ref{lem:random}, proved independently in Section~\ref{sec:uniform}, gives the desired upper bound.
Indeed, this threshold eventually exceeds $(\log n)^4$ and $2g^{-1/4}\le2\exp(-c\sqrt{\log n})$.
Henceforth assume $g<\exp(4c\sqrt{\log n})$ and put $Y=n/g$.
In this range $0\le\sqrt{\log n}-\sqrt{\log Y}=(\log g)/(\sqrt{\log n}+\sqrt{\log Y})\le4c$, so $Y\to\infty$ uniformly in $g$.

For primes $u,v$ and an integer $k\ge1$ to be chosen, set $q=u^2+u+1$, $H=q^k$ and $b=g(v^2+v+1)$.
As $q$ is odd, Lemmas~\ref{lem:borrow} and~\ref{lem:digits} applied to a Singer basis of size $u+1$ give $|D|=(u+1)^k$ and $s<q/2$.
For the low digit take the full preimage $C$ in $C_b$ of a Singer basis of $C_{b/g}$ of size $v+1$.
For each $t\in C_b$, fix a pair representing its image modulo $b/g$.
Each of the $g$ lifts $y$ of the second entry gives a distinct pair $(y+t,y)$ in $C\times C$.
This works even when $t$ projects to zero. Thus $C$ is a $g$-difference basis of size $g(v+1)$.

Provided $0\le n-bH<b$ and $b\ge g(3+2s^k)$, Proposition~\ref{prop:modulus} with $K$ trivial gives
\begin{equation}\label{eq:cycbound}
 \frac{\eta_g(C_n)}{\sqrt{gn}}
 \le \frac{v+1}{\sqrt{v^2+v+1}}
     \left(\frac{u+1}{\sqrt q}\right)^k+5\sqrt{3/H+2^{1-k}},
\end{equation}
where we used $n\ge bH$ and $(s/q)^k<2^{-k}$.
As $(u+1)/\sqrt q=1+O(1/u)$, we have $((u+1)/\sqrt q)^k=1+O(k/u)$ whenever $k/u=o(1)$.
The exceptional blocks contribute $O(2^{-k/2})$, so we take $u$ of order $2^{k/2}$ to make both contributions $O(k2^{-k/2})$.

Choose $0<\theta<19/99$ depending only on $c$ so that $\tfrac12\sqrt{\theta\log 2}>c$, and take
\[
 k=\left\lfloor\sqrt{\theta\log Y/\log 2}\right\rfloor,\;
 2^{k/2}\le u\le 2^{k/2+1},
\]
where the prime $u$ exists by Bertrand's postulate.
Then $\log H=k^2\log 2+O(k)=\theta\log Y+O(\sqrt{\log Y})$.

To see the restriction on $\theta$, let $t>0$ satisfy $t^2+t+1=Y/H$.
The choice $v=t$ would give $bH=n$.
By Baker, Harman and Pintz \cite[Theorem~1]{BakerHarmanPintz2001}, for large $t$ there is a prime $v\in[t-t^{21/40},t]$.
Since $v\sim t=Y^{(1-\theta)/2+o(1)}$, we obtain
\[
 0\le\frac{n-bH}{b}
 =H\frac{(t-v)(t+v+1)}{v^2+v+1}
 \ll Ht^{-19/40}=Y^{(99\theta-19)/80+o(1)}=o(1).
\]
Also $b/(gH)\sim Y/H^2=Y^{1-2\theta+o(1)}\to\infty$.
Thus $0\le n-bH<b$ and $b\ge g(3+2s^k)$ for large $n$, since $s^k\le H$.

Since $(v+1)/\sqrt{v^2+v+1}=1+O(1/v)$ and $1/v$ and $H^{-1/2}$ decay as powers of $Y$, the relative error in~\eqref{eq:cycbound} is
\[
 O(k2^{-k/2})
 =O\!\left(\sqrt{\log Y}\exp\!\left(-\tfrac12\sqrt{\theta\log 2}\sqrt{\log Y}\right)\right)
 =O_c\!\left(\exp(-c\sqrt{\log n})\right).
\]
Here the floor in $k$ changes the exponent by $O(1)$, and $\sqrt{\log Y}=\sqrt{\log n}+O_c(1)$. The strict inequality $\tfrac12\sqrt{\theta\log 2}>c$ absorbs the factor $\sqrt{\log Y}$.
The lower bound follows by counting.
\end{proof}

For the application in Section~\ref{sec:groups} we need the case of bounded rank. When every cyclic factor grows, we can simply take a product of cyclic bases.
The point of allowing $K$ in Proposition~\ref{prop:modulus} is to absorb the bounded factors into one growing factor without losing a constant in the estimate.

\begin{corollary}\label{cor:rank}
For fixed $g$ one has $\eta_{g}(G) \sim \sqrt{g|G|}$ as $|G| \to \infty$ through finite abelian groups of bounded rank.
\end{corollary}

\begin{proof}
We first treat $K\times C_n$ with $K$ fixed, by induction on $|K|$.
The case $|K|=1$ is Theorem~\ref{thm:cyclic}.
Otherwise choose a decomposition $K=K'\times C_\ell$ with $\ell>1$.
Fix a prime $u$ and an integer $k\ge1$ and form $D$ as above with $q=u^2+u+1$ and $H=q^k$.
This time we are free to choose $b$ coprime to $\ell$.
Take the largest integer $b\le n/H$ congruent to $1$ modulo $\ell$.
For fixed $H$ we have $0\le n-bH<\ell H<b$ for large $n$, and the Chinese remainder theorem gives
\[
 K\times C_b\simeq K'\times C_{\ell b}.
\]
By induction this group has a $g$-difference basis of size $(1+o(1))\sqrt{g|K|b}$.
For large $n$ we have $b\ge g(3+2s^k)$ and $b\sim n/H$. We divide~\eqref{eq:modulus} by $\sqrt{g|K|n}$ and take the upper limit to obtain
\[
 \limsup_{n\to\infty}\frac{\eta_g(K\times C_n)}{\sqrt{g|K|n}}
 \le \left(\frac{u+1}{\sqrt q}\right)^k+5\sqrt{|K|(3/H+2^{1-k})}.
\]
For fixed $k$, we first let $u$ tend to infinity through the primes. The required upper bound follows on letting $k\to\infty$.

Finally, let $G$ run through any sequence of groups of bounded rank and order tending to infinity.
Since the rank is the minimum number of generators, the number of nontrivial invariant factors is bounded.
Pass to a subsequence on which this number is fixed and each factor has constant order or order tending to infinity.
Combine all the constant factors with one growing factor and apply the preceding argument.
On each remaining factor use an ordinary difference basis from Theorem~\ref{thm:cyclic}.
Representation counts multiply in a direct product, so this gives a $g$-difference basis of $G$ of size at most $(1+o(1))\sqrt{g|G|}$.
The matching lower bound follows from~\eqref{eq:diffcount}.
This suffices, since any sequence violating the upper bound by a fixed positive proportion would have no such subsequence.
\end{proof}

\section{A lifting construction}\label{sec:vectors}

We now consider the product of a fixed group and a vector space of growing dimension.
Besides the two kinds of bases, the construction gives the families of sets we shall use in Section~\ref{sec:groups} to cover differences and sums between distinct cosets.

\begin{proposition}\label{prop:vectors}
Fix a finite abelian group $K$, a prime $p$, and integers $g \ge 1$ and $m \ge 2$. Let $E = K \times \F_{p}^{d}$ and $N = |E|$. As $d \to \infty$ the following assertions hold.
\begin{enumerate}[label=(\roman*)]
\item For a prescribed sign $\sigma \in \{1, -1\}$, there are sets $A_{1}, \dots, A_{m} \subseteq E$, each of size at most $(1 + o(1))\sqrt{gN}$, such that $r_{A_{i} + \sigma A_{j}}(z) \ge g$ for all $i < j$ and every $z \in E$.
\item $\eta_{g}(E) = (1 + o(1))\sqrt{gN + \eps|E[2]|}$.
\item $\nu_{g}(E) = (1 + o(1))\sqrt{2\lceil g/2 \rceil N}$.
\end{enumerate}
In each assertion one may replace $o(1)$ by $O_{K,p,g,m}((\log d/d)^{1/12})$.
\end{proposition}

We adapt the lifting argument of \cite[Sections~3--4]{BinaryCoverings}. We first pass from a small quotient to its product with $\F_q^{2a+1}$, where $q$ is a power of $p$.
Suppose we put at most $q^a$ points above each selected vertex in the quotient.
An ordered pair then accounts for at most $q^{2a}$ points in a fibre of size $q^{2a+1}$, so even to cover the fibre once we need at least $q$ pairs.
We shall use $q+1$ pairs for each such covering.
Indeed, the $q+1$ lines through the origin in $\F_q^2$ cover the plane, and their inverse images under a coordinate projection cover $\F_q^{2a+1}$.

The difficulty is that a point of the quotient may occur in pairs representing many different elements.
For each element we shall therefore look for pairs with disjoint endpoints and group them into batches of $q+1$.
We use a separate two-dimensional direct factor for each batch, so that each point is subject to at most one condition in each factor.
This will allow us to choose the sets above the selected points simultaneously.

\begin{proof}[Proof of Proposition~\ref{prop:vectors}]
We take $\sigma=-1$ in~(ii) and $\sigma=1$ in~(iii).
We carry out the three constructions separately. All implicit constants may depend on $K,p,g,m$.

\medskip
\noindent\emph{Step 1. Choosing disjoint pairs.}
Let $q=p^\ell$ be the largest power of $p$ at most $c_0(d/\log d)^{1/3}$, where $c_0>0$ depends only on $K,p,g,m$ and will be fixed in Step~2.
Take $L=K\times\F_p^s$ with $s\ge0$ minimal subject to $s\equiv d-\ell\pmod 2$ and $|L|\ge q^3$.
Let $M$ denote the order of $L$. For large $d$ we have $s\ge2$, so by minimality $q^3\le M<p^2q^3$ and $s=O(\log q)$.
The parity condition will leave an even number of coordinates for the last part of the construction.

In~(i) we work with $m$ labelled copies of $L$, so that $(i,x)$ and $(j,x)$ are distinct vertices whenever $i\ne j$.
In~(ii) and~(iii) we use a single copy.
In each construction we group the following unordered pairs of distinct vertices into rows according to the elements they represent in $L$.
The number $h$ of batches per row depends on whether reversing an edge gives a second representation of the same target.
\begin{enumerate}[label=(\roman*)]
\item For each $i<j$ and $z\in L$, the $M$ pairs $\{(i,x),(j,y)\}$ with $x+\sigma y=z$ form a matching.
Only the order with label $i$ first is relevant, so $h=g$.
\item Omit the target zero. For each row $\{z,-z\}$ with $z\ne0$, take the edges $\{x,y\}$ with $x-y=\pm z$.
If $2z\ne0$, each vertex $x$ has the two distinct neighbours $x\pm z$.
There are $M$ edges, each with a unique orientation giving $z$, and we take $h=g$.
If $2z=0$, the $M/2$ edges form a matching and both orientations give $z$, so $h=\lceil g/2\rceil$.
For odd $p$ we omit these last rows, since $L[2]=K[2]\times\{0\}$ has size at most $|K|$.
\item For each $z\in L$, the pairs $\{x,y\}$ with $x+y=z$ and $x\ne y$ form a matching of size $(M-|\{x:2x=z\}|)/2$.
Both orders give $z$, so $h=\lceil g/2\rceil$.
For odd $p$, doubling is invertible on the vector space factor and we lose at most $|K|$ vertices to the diagonal.
For $p=2$ we omit the at most $|K|$ targets in $2L=2K\times\{0\}$, leaving no diagonal pairs.
\end{enumerate}
A target is a triple $(i,j,z)$ in~(i) and an element $z\in L$ in~(ii) and~(iii).
In~(ii) distinct targets $z$ and $-z$ share a row. In all three constructions each unordered edge occurs in at most one row.

In each row that we retain, we want the expected number of selected edges to exceed $h(q+1)$.
Put $\alpha=q^{-1/4}$ and select each vertex independently with probability
\begin{equation}\label{eq:selection}
 (1+\alpha)\sqrt{q/M}\,w(x),
\end{equation}
where $x$ is its point in $L$.
In~(i) put $w\equiv\sqrt g$ for every $p$. Use the same constant in~(ii) when $p$ is odd. In~(iii) put $w\equiv\sqrt{2\lceil g/2\rceil}$.

It remains to choose $w$ in~(ii) for $p=2$.
When $g$ is odd, the nonzero elements of $T=L[2]$ require one extra ordered representation.
To favour these differences, put $J=[L:T]=|2K|$ and take
\[
 w(x)=\sqrt{g+\eps/J}+\sqrt{\eps/J}\,(J\mathbf 1_T(x)-1).
\]
For even $g$ this reduces to $w\equiv\sqrt g$. The second summand has mean zero, and $|T\cap(z+T)|=(M/J)\mathbf 1_T(z)$.
Hence
\begin{equation}\label{eq:weights}
 \frac1M\sum_{x\in L}w(x)w(x-z)
 =g+\frac{\eps}{J}+\frac{\eps}{J}\bigl(J\mathbf 1_T(z)-1\bigr)
 =g+\eps\mathbf 1_T(z).
\end{equation}
Let $\bar w$ denote the mean of $w$.
The weights are positive and bounded in terms of $K$ and $g$, so~\eqref{eq:selection} is at most one for large $q$.

\begin{claim}\label{cl:match}
One can select at most
\begin{equation}\label{eq:size}
 (1+2\alpha)\bar w\sqrt{qM}
\end{equation}
vertices in each copy of $L$ so that, for all but $O(M/\sqrt q)$ targets, the corresponding row contains a matching of $h(q+1)$ edges with both endpoints selected.
\end{claim}

\begin{claimproof}{cl:match}
In each copy the number of selected vertices has mean $(1+\alpha)\bar w\sqrt{qM}$ and variance at most its mean.
By Chebyshev's inequality the probability that any of the at most $m$ copies violates~\eqref{eq:size} is $O(1/(\alpha^2\sqrt{qM}))=o(1)$.

Fix a row that we have not omitted.
Let $Y$ count the edges with both endpoints selected and let $Z$ count unordered pairs of these edges sharing a vertex.
From each conflicting pair choose one edge. After deleting the union of these choices we are left with a matching of size at least $Y-Z$.

Consider first~(ii) with $p=2$.
For a representative $z$ of the row $\{z,-z\}$, the sum in~\eqref{eq:weights} includes the weight product of each edge once if $z\notin T$ and twice if $z\in T$.
Since $(g+\eps)/2=\lceil g/2\rceil$, we obtain
\[
 \E Y=(1+\alpha)^2 q\,
    \frac{g+\eps\mathbf 1_T(z)}{1+\mathbf 1_T(z)}
    =(1+\alpha)^2hq .
\]
In the remaining cases, multiply the number of edges by $(1+\alpha)^2\bar w^2q/M$.
In~(i) the labels distinguish the endpoints even if $x=y$, so their selections are independent.
Thus, uniformly over the rows under consideration,
\[
 \E Y=(1+\alpha)^2hq(1+O(|K|/M)),
\]
where the error accounts for the diagonal in~(iii) for odd $p$.

Every row has maximum degree at most two, so there are $O(M)$ pairs of incident edges.
Each such pair requires three distinct vertices, whose joint selection probability is $O((q/M)^{3/2})$ by~\eqref{eq:selection}.
Disjoint edges have independent indicators, and the covariance for incident edges is at most their joint selection probability. Since $M\ge q^3$, we obtain
\[
 \E Z=O(M(q/M)^{3/2})=O(1),\;
 \Var Y\le \E Y+2\E Z=O(q).
\]
For large $q$ we have
\[
 \E Y-h(q+1)=hq(2\alpha+\alpha^2-1/q+O(|K|/M))\ge\alpha hq.
\]
Thus if $Y-Z<h(q+1)$, then either $Y<\E Y-\alpha hq/2$ or $Z>\alpha hq/2$.
Chebyshev's and Markov's inequalities yield
\[
 \Prob(Y-Z<h(q+1))
 \le \frac{4\Var Y}{(\alpha hq)^2}+\frac{2\E Z}{\alpha hq}
 =O(q^{-1/2}).
\]

Call a target exceptional if we omitted it or its row has no such matching. By the deletion argument, a retained row can fail only if $Y-Z<h(q+1)$.
There are $O(|K|)$ omitted targets, including zero in~(ii), and at most two targets per row.
By linearity of expectation the expected number of exceptional targets is $O(M/\sqrt q)$, regardless of dependencies between rows.
By Markov's inequality their number is at most twice its mean with probability at least $1/2$, whereas~\eqref{eq:size} holds in all copies with probability $1-o(1)$.
Hence some selection satisfies both requirements.
\end{claimproof}

Fix such a selection.
In each nonexceptional row split a matching of size $h(q+1)$ into $h$ batches of $q+1$ edges.
Since each construction has at most $\binom m2 M$ rows and $h\le g$, we need at most $a=g\binom m2 M$ batches.

\medskip
\noindent\emph{Step 2. Lifting the pairs.}
Put $R=L\times V$ with $V=(\F_q^2)^a\times\F_q$, and let $b=(d-s-(2a+1)\ell)/2$.
By the parity condition on $s$, the number $b$ is an integer. Since $s=O(\log q)$ and $a=O(q^3)$, we have
\[
 s+(2a+1)\ell+2\lceil\log_p(m|R|)\rceil=O(q^3\log q),
\]
because $\log_p|R|=\log_p M+(2a+1)\ell$.
The implicit constant is independent of $c_0$. As $q^3\log q\le c_0^3d$ for large $d$, we may fix $c_0$ so that the left-hand side is at most $d$.
Thus $b\ge\lceil\log_p(m|R|)\rceil$ and $E\simeq R\times W$ as additive groups, where $W=\F_p^{2b}$ and $p^b\ge m|R|$.

Give each batch its own factor $\F_q^2$ of $V$ and assign the $q+1$ lines through zero in that factor bijectively to its edges.
Let $H_e$ be the inverse image of the line for $e$ under projection onto this factor.
The hyperplanes of each batch cover $V$.

For a selected vertex $v$, let $U_v=\bigcap_{e\ni v}H_e$, with the intersection taken over the chosen edges incident to $v$. If there are none, set $U_v=V$.
Choose the $\F_q$-linear maps $P_v:\F_q^a\to U_v$ independently and uniformly.
For each copy of $L$ form a set in $R$ by taking the union of $\{x\}\times\operatorname{im}P_v$ over its selected vertices $v$, where $x$ is the point of $L$ underlying $v$.

In~(i) orient each edge from the smaller label to the larger. In~(ii) fix a representative $z_0$ of each row $\{z_0,-z_0\}$ and orient its edges to give $z_0$.
Either orientation works in~(ii) when $2z_0=0$, and in~(iii) for every edge.
For an edge $e$ oriented from $v$ to $w$, put
\[
 T_e:\F_q^a\oplus\F_q^a\longrightarrow H_e,\;
 T_e(x,y)=P_vx+\sigma P_wy.
\]

\begin{claim}\label{cl:edge}
For every chosen edge $e=\{v,w\}$,
\begin{equation}\label{eq:planes}
 U_v+U_w=H_e.
\end{equation}
The probability that $T_e$ fails to be onto is at most $(1+2/q)/(q-1)$, independently of $a$.
\end{claim}

\begin{claimproof}{cl:edge}
Each batch is a matching. Thus $U_v$ is a product of one line in each factor whose batch meets $v$, the full plane in every other two-dimensional factor, and the final copy of $\F_q$.
In the factor assigned to the batch of $e$, the spaces $U_v$ and $U_w$ have the same line.
In any other plane either one vertex is unrestricted or the two vertices lie on distinct edges of the corresponding batch, since no edge occurs twice.
In the latter case the two assigned lines span the plane. As $U_v$ and $U_w$ are direct products of their coordinate subspaces, we may take their sum factor by factor. This proves~\eqref{eq:planes}.

The domain of $T_e$ and the hyperplane $H_e$ both have dimension $2a$ over $\F_q$. Thus $T_e$ fails to be onto precisely when its kernel contains a line.
For $x\ne0$, extend $x$ to a basis of $\F_q^a$. The images of the basis vectors under $P_v$ are independent and uniform on $U_v$, so $P_vx$ is uniform on $U_v$.
If $x,y\ne0$, then $P_vx$ and $P_wy$ are independent since the endpoints are distinct, even when they are different labelled copies of the same point.
By~\eqref{eq:planes} their signed sum is uniform on $H_e$, since every fibre of the linear map $(u,u')\mapsto u+\sigma u'$ has the same size.
Thus $\Prob(T_e(x,y)=0)=q^{-2a}$.
If only one component is nonzero, the probability is at most $q^{-(a+1)}$.
Indeed, the product description gives $\dim U_v\ge 2a+1-a=a+1$ for every $v$.
All nonzero vectors on a line define the same kernel event. There are $(q^a-1)^2/(q-1)$ lines with both components nonzero and $2(q^a-1)/(q-1)$ with just one nonzero component. By the union bound,
\begin{equation}\label{eq:failure}
 \Prob(T_e\text{ is not onto})
 \le \frac{(q^a-1)^2}{q-1}q^{-2a}
   +\frac{2(q^a-1)}{q-1}q^{-(a+1)}
 \le \frac{1+2/q}{q-1}.
\end{equation}
In particular the bound is uniform in the number of batches.
\end{claimproof}

Each vertex contributes at most $q^a$ points, so by~\eqref{eq:size} the size of each set in $R$ is at most
\[
 (1+2\alpha)\bar w\sqrt{qM}\,q^a=(1+2\alpha)\bar w\sqrt{|R|}.
\]
If $T_e$ is not onto, we set aside its entire hyperplane $H_e$, which occupies a $1/q$ fraction of $V$.

\begin{claim}\label{cl:coverage}
The maps can be chosen so that every point outside a set $X\subseteq R$ of size $O(|R|/\sqrt q)$ has at least $g$ distinct ordered representations.
In~(i) this holds for every $i<j$ with the same $X$.
In~(ii) and~(iii) the two entries of each chosen representation have distinct projections onto $L$.
\end{claim}

\begin{claimproof}{cl:coverage}
For each choice of maps, include in $X$ the fibre $\{z\}\times V$ of each exceptional target.
For every edge $e$ with $T_e$ not onto, also include $\{z\}\times H_e$ for each target of its row.
Take $X$ to be the union of these sets, using the coordinate $z$ of a triple $(i,j,z)$ in~(i) and including both signs in~(ii).

Fix $(z,\xi)\notin X$ and, in~(i), fix $i<j$.
In each batch of the corresponding row choose an edge $e$ with $\xi\in H_e$.
Since $(z,\xi)\notin X$, the map $T_e$ is onto.
In~(i) a preimage of $\xi$ supplies one ordered pair with the prescribed labels. In~(iii) the two summands project to distinct points of $L$, so their two orders give distinct representations.

In~(ii) a preimage of $\xi$ gives a representation of $(z_0,\xi)$.
For the other sign we use $-\xi\in H_e$ and reverse the pair obtained from a preimage of $-\xi$. This represents $(-z_0,\xi)$.
If $2z_0\ne0$, exactly one of $z_0,-z_0$ equals $z$.
If $2z_0=0$, both pairs represent $(z,\xi)$. They are distinct even when $\xi=-\xi$, because their first entries project to different endpoints of $e$.
The batches of a row are disjoint parts of a single matching. Hence, with the labels fixed in~(i), projection to $L$ distinguishes the ordered pairs from different batches in all three cases.
We thus obtain at least $g$ ordered pairs, since $h=g$ when each batch supplies one pair and $h=\lceil g/2\rceil$ when it supplies two.

By Claim~\ref{cl:match} the exceptional targets contribute $O(|R|/\sqrt q)$ points to $X$.
Each failed edge contributes at most $2|V|/q$ points.
With the matchings fixed, linearity of expectation and~\eqref{eq:failure} give
\[
 \E|X|\le O(|R|/\sqrt q)+a(q+1)\frac{1+2/q}{q-1}\frac{2|V|}{q}
 =O(|R|/\sqrt q).
\]
Here the second term is $O(|R|/q)$ since $a=O(M)$. No independence between edge failures is needed.
Thus some choice of maps has the required property.
\end{claimproof}

Fix the maps and representations given by Claim~\ref{cl:coverage}. We now lift from $R$ to $E$.
Identify $W$ with $\F_{p^b}^2$. In~(i) assign a distinct line through zero to each labelled point $(i,r)$, where $r$ lies in the $i$th set in $R$.
Thus the same $r$ in two different sets receives two different lines. In~(ii) and~(iii) assign a distinct line to each point of the single set.
There are at most $m|R|$ assignments and $p^b+1>m|R|$ lines.
Replace each point in each set by its product with its assigned line.
Every chosen pair outside $X$ uses distinct lines, by its labels in~(i) and by its distinct projections onto $L$ in~(ii) and~(iii).
For two distinct lines $B,B'$, the map $(b,b')\mapsto b+\sigma b'$ is a bijection from $B\times B'$ onto $W$. Thus each pair lifts uniquely to each point of the target fibre.
Projection to $R$ distinguishes the lifted pairs, with the label pair held fixed in~(i).
The size of each set is multiplied by $p^b=\sqrt{|W|}$, giving at most $(1+2\alpha)\bar w\sqrt N$ points.

We use a single subgroup of $W$ to cover all remaining fibres.

\begin{claim}\label{cl:repair}
There is a set of at most $(p+g)\sqrt{|X||W|}$ points in $E$ whose ordered sums and ordered differences each cover $X\times W$ at least $g$ times.
\end{claim}

\begin{claimproof}{cl:repair}
If $X$ is empty, take the empty set.
Otherwise choose an $\F_p$-subspace $H\le W$, identified with $\{0\}\times H$ in $R\times W$, such that
\[
 \sqrt{|X||W|}\le |H|<p\sqrt{|X||W|}.
\]
This is possible since $|X|\le|R|\le|W|$ and successive subspace orders differ by a factor of $p$.
Also $|H|\ge\sqrt{|W|}\ge g$ for large $d$.
The set $X\times W$ is a union of full cosets of $H$. Take $H$ together with $g$ distinct points from each of these cosets.
For $z\in X\times W$ each chosen $x\in z+H$ gives the representation $(x,\sigma(z-x))$.
Its second entry lies in $H$ for either sign and the first entries distinguish the $g$ representations.
There are $|X||W|/|H|$ such cosets, so the total size is at most
\[
 |H|+g|X||W|/|H|\le(p+g)\sqrt{|X||W|}. \qedhere
\]
\end{claimproof}

Adjoin the set in Claim~\ref{cl:repair} to every set constructed above. In~(i), for each $z\in X\times W$ the same $g$ representations of $z$ work for all label pairs.
Since $|X|=O(|R|/\sqrt q)$ by Claim~\ref{cl:coverage}, this adds $O(q^{-1/4}\sqrt N)$ points per set.
Each set now has size at most $(\bar w+O(q^{-1/4}))\sqrt N$.
By maximality, $q>(c_0/p)(d/\log d)^{1/3}$, whence $q^{-1/4}=O_{K,p,g,m}((\log d/d)^{1/12})$.

In~(i) we have $\bar w=\sqrt g$.
For $i\ne j$ we have $|A_i||A_j|\ge gN$ by summing the representation counts. Since $m\ge2$, the upper bound for $|A_j|$ supplies the matching lower bound for each $|A_i|$.
In~(ii) we have $|E[2]|/N=1/|2K|$ for $p=2$ and $|E[2]|/N=O(p^{-d})$ otherwise.
Hence $\bar w^2=g+\eps|E[2]|/N+O(p^{-d})$.
In~(iii) we have $\bar w^2=2\lceil g/2\rceil$.
For fixed $g$, the lower bounds in~\eqref{eq:diffcount} and~\eqref{eq:sumcount} differ from the stated main terms by at most $O(1)$ after solving for $|A|$. This completes the proof.
\end{proof}

\begin{remark}\label{rem:balance}
The choice of $\alpha$ balances the excess in~\eqref{eq:size} against the cost of covering the exceptional fibres.
More generally, suppose $\alpha\to0$ and $\alpha\sqrt q\to\infty$.
In Claim~\ref{cl:match} the probability of violating~\eqref{eq:size} is still $O(1/(\alpha^2q^2))=o(1)$ and $\E Y-h(q+1)\ge\alpha hq$ for large $q$.
We can therefore keep the exceptional proportion at $O(1/(\alpha^2q)+1/(\alpha q))=O(1/(\alpha^2q))$.
The failed edges in Claim~\ref{cl:coverage} contribute only $O(1/q)$ in expectation.
By Claim~\ref{cl:repair} the total relative error is $O(\alpha+1/(\alpha\sqrt q))$, whose two terms balance at $\alpha=q^{-1/4}$.
\end{remark}

\section{Proofs of Theorems~\ref*{thm:difference} and~\ref*{thm:additive} for fixed \texorpdfstring{$g$}{g}}\label{sec:groups}

Suppose that $u$ and $v$ are two elements of a quotient $G/H$ and that we wish to represent every element of the coset $u+\sigma v$.
Choose representatives $t(u),t(v)\in G$.
For $A,B\subseteq H$ we have
\[
 r_{(t(u)+A)+\sigma(t(v)+B)}(z)
 =r_{A+\sigma B}\bigl(z-t(u)-\sigma t(v)\bigr)
 \;(z\in t(u)+\sigma t(v)+H).
\]
Thus a single representation in the quotient suffices to cover a whole coset with multiplicity $g$, provided that $r_{A+\sigma B}(w)\ge g$ for every $w\in H$.
We shall need a family of sets in the kernel with this property for every pair of distinct indices.
Fix integers $m\ge2$ and $g\ge1$ and a sign $\sigma\in\{-1,1\}$.
An indexed family $A_1,\ldots,A_m\subseteq G$ is a \emph{system of multiplicity $g$} for $\sigma$ if
\begin{equation}\label{eq:system}
r_{A_{i} + \sigma A_{j}}(x) \ge g\;(i < j,\; x \in G).
\end{equation}
The indices matter here. The sets may overlap or even coincide, and we make no assumption on their sizes.
Since $r_{A_j+\sigma A_i}(x)=r_{A_i+\sigma A_j}(\sigma x)$, the condition holds for every $i\ne j$.
For differences, if the sets have equal size and equality holds throughout~\eqref{eq:system}, they form a non-disjoint pairwise strong external difference family \cite{HuczynskaHume2025,HuczynskaNg2024}.
For the classical disjoint setting, see Paterson and Stinson \cite{PatersonStinson2016}.

By summing~\eqref{eq:system} over $G$, we obtain $|A_i||A_j|\ge g|G|$ for $i\ne j$.
The next lemma shows that all $m$ sets can simultaneously have size close to $\sqrt{g|G|}$ in the two cases of interest.

\begin{lemma}\label{lem:system}
Fix $m\ge2$ and $g\ge1$. As $|G|\to\infty$ through finite abelian groups, there is a system $A_1,\ldots,A_m$ of multiplicity $g$ for differences with
\[
 \max_{1\le i\le m}|A_i|\le (1+o(1))\sqrt{g|G|}.
\]
If the exponent of $G$ is at most a fixed $P$, there is also a system of multiplicity $g$ for sums satisfying the same bound.
The error may depend on $m,g$ and, for sums, on $P$.
\end{lemma}

In groups of bounded rank we may take $m$ copies of the same $g$-difference basis from Corollary~\ref{cor:rank} to obtain a system for differences.
At the other extreme, Proposition~\ref{prop:vectors}(i) supplies the required sets for both signs when a fixed group is multiplied by a large vector space.
We reduce the general problem to these two cases by taking successive quotients.
As the number of quotients may grow with $|G|$, it is important that we lose nothing at each step.

\begin{proof}[Proof of Lemma~\ref{lem:system}]
We first give a lift that preserves the normalised sizes exactly.

\begin{claim}\label{cl:exact}
Let $\pi:G\to Q$ be a quotient map with kernel $H\simeq\F_p^{2u}$, where $p^u\ge m$.
For a fixed sign $\sigma$, any system $U_1,\ldots,U_m$ for $\sigma$ in $Q$ lifts to a system $A_1,\ldots,A_m$ for the same sign in $G$ satisfying
\begin{equation}\label{eq:exactlift}
 r_{A_i+\sigma A_j}(z)=r_{U_i+\sigma U_j}(\pi(z))\;(i\ne j),\;
 \frac{|A_i|}{\sqrt{|G|}}=\frac{|U_i|}{\sqrt{|Q|}}.
\end{equation}
\end{claim}

\begin{claimproof}{cl:exact}
Identify $H$ additively with $\F_{p^u}^2$ and choose $m$ distinct lines $B_1,\ldots,B_m$ among the $p^u+1$ lines through zero.
Choose arbitrary representatives $t(v)$ of the elements $v\in Q$ and put
\[
 A_i=\bigcup_{v\in U_i}(t(v)+B_i).
\]
Fix $i\ne j$ and $z\in G$.
For each $(v,w)\in U_i\times U_j$ with $v+\sigma w=\pi(z)$, the element $z-t(v)-\sigma t(w)$ belongs to $H$.
The lines $B_i$ and $B_j$ are complementary, so there is a unique pair $(b,b')\in B_i\times B_j$ with
\[
 b+\sigma b'=z-t(v)-\sigma t(w).
\]
Thus $(v,w)$ lifts uniquely to $(t(v)+b,t(w)+b')$, even if $v=w$. Conversely, every representation in $A_i+\sigma A_j$ projects to such a pair. This proves the first identity without any additivity assumption on $t$.
The translates in each $A_i$ lie in distinct cosets of $H$, so $|A_i|=|U_i|p^u$. The second identity follows since $|H|=p^{2u}$.
\end{claimproof}

We now reduce the rank of one direct factor while leaving the other intact.
Fix $r=\lceil\log_2 m\rceil$ and consider any direct product decomposition $G=B\times R$.
Whenever $R$ contains a subgroup $H\simeq\F_p^{2r}$ for some prime $p$, replace $R$ by $R/H$.
The process terminates since the order decreases at each step.
When the process stops, the remaining factor $R'$ has $\dim_{\F_p}\{x\in R':px=0\}<2r$ for each prime $p$.
The maximum of these dimensions is the rank of $R'$, so its rank is less than $2r$.
Each quotient map acts as the identity on $B$ and has kernel $\F_p^{2r}$ with $p^r\ge 2^r\ge m$.
Consequently, any system on $B\times R'$ lifts to $G$ by successive applications of Claim~\ref{cl:exact} in reverse order. The normalised sizes are preserved at each step, regardless of the number of steps.

We choose $B$ so that $|B\times R'|\to\infty$ and we can construct a system on this smaller group.
It suffices to do this along a subsequence of every sequence with $|G|\to\infty$. Indeed, if the lemma failed, there would be a $\delta>0$ and a sequence along which every system had a set of size greater than $(1+\delta)\sqrt{g|G|}$.
After passing to a subsequence, the exponent either tends to infinity or stays bounded.

\emph{The exponent tends to infinity.}
By the invariant factor decomposition we may take $B$ to be cyclic of order equal to the exponent.
Then $B\times R'$ has rank at most $2r$ and order tending to infinity.
Only differences are required in this case. We take $m$ copies of the same $g$-difference basis supplied by Corollary~\ref{cor:rank}.

\emph{The exponent stays bounded.}
Let $P_0$ bound the exponents on this subsequence.
Only finitely many cyclic prime-power types occur, so along a further subsequence a fixed $C_{p^a}$ occurs with multiplicity $k\to\infty$.
Take $u=\lfloor k/2\rfloor$ and $B=C_{p^a}^{2u}$, leaving any unpaired copy in $R$.
As $R'$ has rank at most $2r-1$ and exponent at most $P_0$, its order is at most $P_0^{2r-1}$.
Passing to a subsequence, we may assume $R'\simeq K$ for a fixed group $K$.
Now $B/pB\simeq\F_p^{2u}$, so Proposition~\ref{prop:vectors}(i) gives a system for either sign in $(B/pB)\times K$.
For $1\le j<a$, the map $B/p^{j+1}B\to B/p^jB$ has kernel $p^jB/p^{j+1}B\simeq\F_p^{2u}$.
Since $p^u\ge m$ for large $u$, we may apply Claim~\ref{cl:exact} to these maps in order of increasing $j$, with the identity on $K$.
This yields a system in $B\times K$, since $p^aB=\{0\}$. If $a=1$, the initial system already lies in this group.
In either case the lift from $B\times R'$ to $G$ preserves the required estimate.
\end{proof}

\begin{remark}\label{rem:nonsplit}
The lift in Claim~\ref{cl:exact} works even for nonsplit extensions.
For example, the reduction map $C_{p^2}^{2u}\to\F_p^{2u}$ has no homomorphic section, since every element annihilated by $p$ lies in the kernel.
Changing the representatives merely changes the element of the kernel that the two complementary lines must represent.
\end{remark}

\subsection{Difference bases}

For differences, condition~\eqref{eq:system} implies $r_{A_i-A_i}(0)=|A_i|\ge g$, since $|A_i|\ge r_{A_i-A_j}(0)$ for any $j\ne i$.
For nonzero $z$ the same lower bound need not hold for $r_{A_i-A_i}(z)$.
For example, the two coordinate axes in $\F_p^2$ form a system of multiplicity one for differences, but all differences within either axis lie on that axis.
Thus if we place just one set in each chosen coset, the nonzero differences in the kernel require separate attention.
For this purpose we use two crude bounds valid for every finite abelian group $G$ of order $N$,
\begin{equation}\label{eq:rough}
 \Delta(G)\le 4\sqrt N,\;\eta_g(G)\le 4g\sqrt N\;(1\le g\le N).
\end{equation}
The first follows from the stronger bound of Kozma and Lev \cite[Theorem~1]{KozmaLev1992} discussed in the introduction.
For the second, take the union of the translates of a minimum difference basis by $g$ distinct shifts $t\in G$.
Each representation $z=x-y$ gives $g$ distinct pairs $(x+t,y+t)$, even when $z=0$.

We think of the sets in Lemma~\ref{lem:system} as colours assigned to the points of a quotient basis.
The lemma requires the number of colours to stay fixed as the kernel grows. For a fixed quotient we can simply give each point its own colour.
For a growing cyclic quotient we colour by intervals, so that all differences within a colour lie in a single short interval.

\begin{proof}[Proof of Theorem~\ref{thm:difference} for fixed $g$]
Let $\pi:G\to Q$ be a quotient map with kernel $W$ and let $D\subseteq Q$ be a difference basis.

\begin{claim}\label{cl:coloured}
Suppose $D$ is coloured with $m$ colours and $A_1,\ldots,A_m$ form a difference system of multiplicity $g$ in $W$.
There is a set $A\subseteq G$ of size at most $|D|\max_i|A_i|$ such that $r_{A-A}(z)\ge g$ whenever $\pi(z)$ is a difference of two points of distinct colours.
\end{claim}

\begin{claimproof}{cl:coloured}
For each $u\in D$ choose a lift $t(u)$, and let $A$ be the union of the sets $t(u)+A_i$ over all $u\in D$, where $i$ is the colour of $u$.
This gives the asserted size bound.
If $\pi(z)=u-v$ and $u,v$ have distinct colours $i,j$, then $z-t(u)+t(v)\in W$ has at least $g$ representations in $A_i-A_j$.
We obtain the required representations of $z$ by translating the first entry by $t(u)$ and the second by $t(v)$.
\end{claimproof}

As in Lemma~\ref{lem:system}, it suffices to find a suitable subsequence of any sequence with $|G|\to\infty$.
First pass to a subsequence on which the exponent tends to infinity or stays bounded. In the latter case pass further so that $|2G|$ tends to infinity or stays bounded.
This leaves three cases. In the first two, $|2G|\to\infty$, so $|G[2]|/|G|=1/|2G|\to0$ and an upper bound of $(1+o(1))\sqrt{g|G|}$ suffices.

\medskip
\noindent\emph{Case 1. The exponent tends to infinity.}
Let $n$ denote the exponent of $G$. By the invariant factor decomposition, $G=C_n\times W$ for some $W$, so $|2G|\ge n/2$.
If $|W|$ stays bounded, Corollary~\ref{cor:rank} applies.
Otherwise pass to a subsequence with $|W|\to\infty$.
Take $Q=C_n$ and choose $D$ with $|D|\sim\sqrt n$ by Theorem~\ref{thm:cyclic}.
Fix $m\ge5$ and let $A_1,\ldots,A_m$ be the sets in $W$ supplied by Lemma~\ref{lem:system}.
Partition $\{0,\ldots,n-1\}$ into $m$ consecutive intervals of length at most $\ell=\lceil n/m\rceil$ and colour the points of $D$ according to the intervals containing them.
A difference between points of the same colour lies in the image of $[-\ell,\ell]$ modulo $n$.
Claim~\ref{cl:coloured} therefore gives the required multiplicity above every residue outside this interval.

It remains to cover the product of this interval with $W$.
For fixed $m\ge5$ we have $2(2\ell+1)\le n$ for large $n$. By Lemma~\ref{lem:intervals} with one interval of length $2\ell+1$ and multiplicity one, its residues are differences of at most $5\sqrt{2\ell+1}$ points.
Take the product of this set with a $g$-difference basis of $W$ from~\eqref{eq:rough}, available once $|W|\ge g$. Each interval representation combines with $g$ distinct ordered pairs in $W$. Adjoin the product to the set in Claim~\ref{cl:coloured}.
For $n\ge m$ we have $2\ell+1\le5n/m$, so
\[
 \frac{\eta_g(G)}{\sqrt{g|G|}}
 \le\frac{|D|\max_i|A_i|+20g\sqrt{(2\ell+1)|W|}}{\sqrt{gn|W|}}
 \le 1+o_{g,m}(1)+20\sqrt{5g/m}.
\]
For each fixed $m\ge5$, the upper limit along this same subsequence is at most $1+20\sqrt{5g/m}$. The assertion follows on letting $m\to\infty$.

\medskip
\noindent\emph{Case 2. The exponent stays bounded and $|2G|\to\infty$.}
Here a cyclic quotient cannot have arbitrarily large order.
Instead, since $2C_2=\{0\}$ and there are only finitely many cyclic prime-power types, some factor $C_{p^a}$ of order greater than two must occur with unbounded multiplicity.
Pass to a subsequence $(G_j)$ on which this multiplicity tends to infinity.
For fixed $s\ge1$ and all large $j$, project onto $2s$ of these factors if $p$ is odd and onto $s$ if $p=2$. In the first case reduce each coordinate modulo $p$ and in the second modulo $4$, which is possible since then $a\ge2$. Denote the resulting quotient by $Q_s$.

\begin{claim}\label{cl:quotients}
For $Q_s=\F_p^{2s}$ with $p$ fixed and odd, or $Q_s=C_4^s$, we have $\Delta(Q_s)\sim\sqrt{|Q_s|}$ as $s\to\infty$.
\end{claim}

\begin{claimproof}{cl:quotients}
Proposition~\ref{prop:vectors}(ii) with $K$ trivial and $g=1$ settles the odd case. It remains to show
\begin{equation}\label{eq:Cfour}
 \Delta(C_4^s)=(1+o(1))2^s.
\end{equation}
We use a form of the construction of Banakh and Gavrylkiv \cite[Theorems~5.4--5.5]{BanakhGavrylkiv2019Abelian}. Put $q=2^s$ and give $\F_q^2$ the group law
\[
 (x,u)+(y,v)=(x+y,u+v+xy).
\]
Bilinearity gives associativity, and the law is commutative with identity $(0,0)$ and inverse $-(y,v)=(y,v+y^2)$.
Since $2(x,u)=(0,x^2)$ and squaring permutes $\F_q$, the group has exponent four and its doubling image has order $2^s$.
It therefore has $s$ cyclic factors of order four, accounting for its entire order $4^s$.
Now
\[
 (x,0)-(y,0)=(x+y,(x+y)y)
\]
gives every $(z,w)$ with $z\ne0$ by taking $y=w/z$ and $x=z+y$.
Thus the $q$ points $(x,0)$ cover all differences outside $\{0\}\times\F_q$. We adjoin a difference basis of this subgroup of size at most $4\sqrt q$ by~\eqref{eq:rough}.
Together with the counting bound this gives $q\le\Delta(C_4^s)\le q+4\sqrt q$, proving~\eqref{eq:Cfour}.
\end{claimproof}

For fixed $s$ choose a minimum difference basis $D_s$ of $Q_s$ independently of $j$ and give each of its points a distinct colour.
The kernel $W_j$ of $G_j\to Q_s$ has order $|G_j|/|Q_s|\to\infty$.
Every nonzero element of $Q_s$ is a difference of distinct points of $D_s$.
Thus Lemma~\ref{lem:system} with $m=|D_s|\ge2$ and Claim~\ref{cl:coloured} cover $G_j\setminus W_j$ with multiplicity $g$ using at most $(1+o(1))|D_s|\sqrt{g|W_j|}$ points.
A $g$-difference basis of $W_j$ costs at most $4g\sqrt{|W_j|}$ more by~\eqref{eq:rough}. Hence
\[
 \limsup_{j\to\infty}\frac{\eta_g(G_j)}{\sqrt{g|G_j|}}
 \le\frac{|D_s|+4\sqrt g}{\sqrt{|Q_s|}}.
\]
The subsequence $(G_j)$ is the same for every $s$. By Claim~\ref{cl:quotients}, the right-hand side tends to $1$ as $s\to\infty$.

\medskip
\noindent\emph{Case 3. The order of $2G$ stays bounded.}
This is the only case in which the correction for odd $g$ contributes to the leading term.
Every cyclic prime-power factor other than $C_2$ contributes at least two to the product $|2G|$ and has order at most $2|2G|$.
There are at most $\log_2|2G|$ such factors. On a subsequence, therefore, $G=K\times\F_2^d$ with $K$ fixed and $d\to\infty$.
Proposition~\ref{prop:vectors}(ii) now gives~\eqref{eq:difference}, completing the proof for fixed $g$ in view of~\eqref{eq:diffcount}.
\end{proof}

\subsection{Additive bases}

A sum of two distinct quotient elements can be lifted in both orders, so multiplicity $\lceil g/2\rceil$ in the kernel suffices for such sums.
To avoid diagonal pairs we use a $2$-additive basis in the quotient. By Proposition~\ref{prop:vectors}(iii) this costs asymptotically no more than an ordinary additive basis.

\begin{proof}[Proof of Theorem~\ref{thm:additive} for fixed $g$]
Consider any sequence of groups of exponent at most $P$ with $|G|\to\infty$.
Only finitely many cyclic prime-power types occur, so on some subsequence $(G_j)$ the $p$-rank tends to infinity for a fixed prime $p$.
For each fixed $s\ge1$ and all sufficiently large $j$, we obtain a quotient $\pi:G_j\to Q=\F_p^s$ by reducing $s$ cyclic $p$-power factors modulo $p$.

\begin{claim}\label{cl:offdiag}
There is a set $D\subseteq Q$ of size $(1+o(1))\sqrt{2|Q|}$ as $s\to\infty$ such that every nonzero element of $Q$ is a sum of two distinct points of $D$.
\end{claim}

\begin{claimproof}{cl:offdiag}
Let $D$ be a minimum $2$-additive basis of $Q$.
It has the required size by Proposition~\ref{prop:vectors}(iii) with $K$ trivial.
If $z\ne0$, the equation $2u=z$ has one solution for odd $p$ and none for $p=2$.
Since $z$ has at least two ordered representations in $D+D$, at least one is off the diagonal. Its reversal gives a second off-diagonal representation.
\end{claimproof}

Fix $s$ and choose one such $D\subseteq Q$ independently of $j$.
The kernel $W=\ker\pi$ has exponent at most $P$ and order $|G_j|/|Q|\to\infty$.
With $m=|D|\ge2$ and $h=\lceil g/2\rceil$ fixed, Lemma~\ref{lem:system} gives a system $(A_u)_{u\in D}$ for sums in $W$ of multiplicity $h$.
Choose a lift $t(u)$ of each $u\in D$ and set $A=\bigcup_{u\in D}(t(u)+A_u)$.
For $z\notin W$, choose distinct $u,v\in D$ with $\pi(z)=u+v$.
Lift $h$ distinct representations of $z-t(u)-t(v)$ in $A_u+A_v$ by translating the entries by $t(u),t(v)$.
The $h$ resulting pairs project to $(u,v)$ and their reversals to $(v,u)$. These projections are different, so the two lists are disjoint and $r_{A+A}(z)\ge2h\ge g$.

For $W$ itself apply Lemma~\ref{lem:system} with two sets $B_1,B_2$ and multiplicity $g$.
For every $z\in W$ the union $B=B_1\cup B_2$ satisfies $r_{B+B}(z)\ge r_{B_1+B_2}(z)\ge g$, even if the sets overlap.
Thus $A\cup B$ is a $g$-additive basis of $G_j$. For fixed $s$ as $j\to\infty$, we have $|B|\le(2+o(1))\sqrt{g|W|}$ and $|A|\le(1+o(1))|D|\sqrt{h|W|}$. It follows that
\[
 \limsup_{j\to\infty}\frac{\nu_g(G_j)}{\sqrt{|G_j|}}
 \le\frac{|D|\sqrt h+2\sqrt g}{\sqrt{|Q|}}.
\]
This holds on the same subsequence for every fixed $s$.
By Claim~\ref{cl:offdiag}, the right-hand side tends to $\sqrt{2h}$ as $s\to\infty$.
Since every sequence has such a subsequence, the upper bound follows, and~\eqref{eq:sumcount} gives the lower bound.
\end{proof}

\section{Completion of the proofs of Theorems~\ref*{thm:difference} and~\ref*{thm:additive}}\label{sec:uniform}

In Section~\ref{sec:groups} we proved both theorems for each fixed $g$.
It remains to consider $g\to\infty$, in which case the two main terms are asymptotic to $\sqrt{gN}$, where $N=|G|$.
We give two probabilistic constructions.
For large $g$ we choose elements independently, as in the difference case of \cite[Section~6]{Kravitz2021} and \cite[Result~1.5]{LiYip2026}.
For slowly growing $g$ we choose random translates of the sets in Lemma~\ref{lem:system}.
The next lemma is also used in Theorem~\ref{thm:cyclic}. Its proof is independent of Sections~\ref{sec:cyclic}--\ref{sec:groups}.

\begin{lemma}\label{lem:random}
Let $G$ be a finite abelian group of sufficiently large order $N$ and let $(\log N)^4\le g\le N$.
There is a set $A\subseteq G$ of size at most $(1+2g^{-1/4})\sqrt{gN}$ such that
\[
 \min\{r_{A-A}(z),r_{A+A}(z)\}\ge g\;\text{for every }z\in G.
\]
\end{lemma}

For fixed $z$, the pairs with $x+\sigma y=z$ are the directed edges of the permutation $x\mapsto\sigma(z-x)$.
We partition the edges of each cycle into three colour classes. The selection events are independent within each class, although the three counts may be dependent.
H\"older's inequality then gives the same bound for both signs.

\begin{proof}[Proof of Lemma~\ref{lem:random}]
We first allow any $1\le g\le N$ and $0<\alpha\le1$. Put $\beta=(1+\alpha)\sqrt{g/N}$.
If $\beta\ge1$, take $A=G$. Then $|A|=N\le(1+\alpha)\sqrt{gN}$ and each target has $N$ representations for either sign.
Otherwise include each element independently with probability $\beta$.

\begin{claim}\label{cl:moment}
Suppose $\beta<1$. For each $\sigma\in\{-1,1\}$ and $z\in G$, the count $R=r_{A+\sigma A}(z)$ satisfies
\begin{equation}\label{eq:exp}
 \E e^{-tR}\le (1-\beta^2+\beta^2e^{-3t})^{N/3}\;(t>0).
\end{equation}
\end{claim}

\begin{claimproof}{cl:moment}
Colour the edges of each cycle of $x\mapsto\sigma(z-x)$ alternately with two colours, using a third colour on the last edge of each odd cycle.
In particular, a loop receives the third colour and the two directed edges of a $2$-cycle receive different colours.
Let $R_j$ count the edges of colour $j$ with both endpoints in $A$.
No two edges of the same colour share a vertex, so $R_j$ is a sum of independent indicators.
Each has mean $\beta^2$ unless the edge is a loop, in which case its mean is $\beta\ge\beta^2$.
For $t>0$ the factor $1-\rho(1-e^{-3t})$ contributed to $\E e^{-3tR_j}$ by an indicator of mean $\rho$ is decreasing in $\rho$, so it is at most $1-\beta^2+\beta^2 e^{-3t}$.
As there are $N$ edges in all, H\"older's inequality gives
\[
 \E e^{-t(R_1+R_2+R_3)}
 \le\prod_{j=1}^3(\E e^{-3tR_j})^{1/3}
 \le(1-\beta^2+\beta^2e^{-3t})^{N/3}. \qedhere
\]
\end{claimproof}

Apply Markov's inequality to $e^{-tR}$ with $t=\alpha/3$.
By~\eqref{eq:exp}, $1-u\le e^{-u}$ and $N\beta^2=(1+\alpha)^2g$,
\[
 \Prob(R<g)\le e^{tg}\E e^{-tR}
 \le\exp\!\left(\frac g3\bigl[\alpha-(1+\alpha)^2(1-e^{-\alpha})\bigr]\right)
 \le e^{-\alpha^2g/3}.
\]
Indeed, $1-e^{-\alpha}\ge\alpha-\alpha^2/2$ and
$(1+\alpha)^2(\alpha-\alpha^2/2)=\alpha+\alpha^2+\alpha^2(1-\alpha^2)/2\ge\alpha+\alpha^2$.
Also $\E|A|=(1+\alpha)\sqrt{gN}$ and $\Var|A|\le\beta N$.
By Chebyshev's inequality the probability that $|A|$ exceeds its mean by more than $\alpha\sqrt{gN}$ is at most $\beta/(\alpha^2g)$.
By the union bound over the $2N$ choices of sign and target and the single size event, we obtain
\[
 \Prob\!\left(\min_{\sigma,z}r_{A+\sigma A}(z)<g
       \ \text{or}\ |A|>(1+2\alpha)\sqrt{gN}\right)
 \le 2N e^{-\alpha^2g/3}+\frac{\beta}{\alpha^2g}.
\]
Now take $\alpha=g^{-1/4}$. If $\beta\ge1$ we are done. Otherwise the right side is $2Ne^{-\sqrt g/3}+(1+\alpha)/\sqrt N=o(1)$ uniformly for $g\ge(\log N)^4$.
Thus a single set of the required size works for both signs.
\end{proof}

\begin{remark}\label{rem:largeg}
The choice $\alpha=g^{-1/4}$ gives the error needed in Section~\ref{sec:cyclic}.
For $4\log N\le g\le N$, we may instead take $\alpha=2\sqrt{(\log N)/g}\le1$ in the preceding probability bound.
If $\beta=(1+\alpha)\sqrt{g/N}<1$, the bound becomes
\[
 2N^{-1/3}+\frac{\beta}{4\log N}\le 2N^{-1/3}+\frac{1}{4\log N}<1
\]
for all sufficiently large $N$. If $\beta\ge1$, take $A=G$ as before.
Thus for each $g$ in this range there is a set $A=A(G,g)$ of size at most $(1+4\sqrt{(\log N)/g})\sqrt{gN}$ that works simultaneously for both signs.
When $g/\log N\to\infty$, this bound and~\eqref{eq:sumcount} give~\eqref{eq:sums} for groups of arbitrary exponent, since $2\lceil g/2\rceil/g\to1$.
\end{remark}

When $g$ grows arbitrarily slowly, the preceding estimate for a single target no longer suffices for a union bound over $G$.
To see how Lemma~\ref{lem:system} helps, observe that if $D_i+\sigma D_j=G$, then \emph{any} two translates of $D_i$ and $D_j$ still represent every element of $G$.
We take $\ell$ translates, using each of $m$ sets equally often.
This gives $(1-1/m)\ell^2$ ordered pairs of translates coming from distinct indices of the system.
Several such pairs may yield the same ordered pair of elements.
We show that, apart from a small set of targets, we need discard only $O(\ell)$ of these pairs per target to eliminate all repetitions.
This allows us to take $\ell$ only slightly larger than $\sqrt g$.

\begin{proof}[Proofs of Theorems~\ref{thm:difference} and~\ref{thm:additive}]
For a $g$-difference basis $A$ we have $|A|=r_{A-A}(0)\ge g$. Adding $|A|$ to~\eqref{eq:diffcount} and completing the square in~\eqref{eq:sumcount}, respectively, we obtain
\[
 \eta_g(G)^2\ge gN+\eps|G[2]|-\eps,\;
 \nu_g(G)\ge\sqrt{2\lceil g/2\rceil N}-\tfrac12.
\]
Suppose one of the uniform upper bounds fails. Fix the corresponding sign $\sigma$ and, for sums, an exponent bound $P$.
There are then a constant $\delta>0$ and a sequence of groups with $N\to\infty$ and integers $1\le g\le N$ for which the corresponding minimum exceeds $1+\delta$ times its main term.
After passing to a subsequence, either $g$ is constant or $g\to\infty$.
Section~\ref{sec:groups} rules out the first case. In the second, Lemma~\ref{lem:random} excludes $g\ge(\log N)^4$ for all sufficiently large $N$, since each main term is at least $\sqrt{gN}$.
We may therefore assume $g\to\infty$ and $g<(\log N)^4$.

Fix $0<\alpha<\min\{\delta,1/4\}$ and choose $m\ge2$ so large that
\begin{equation}\label{eq:colours}
 (1-1/m)(1+\alpha)^2>1.
\end{equation}
By Lemma~\ref{lem:system} with multiplicity one, there are sets $D_1,\ldots,D_m\subseteq G$ with $D_i+\sigma D_j=G$ for $i\ne j$ and $\max_i|D_i|\le(1+o(1))\sqrt N$.
The error term is independent of $g$, since we apply the lemma with multiplicity one, fixed $m$ and, for sums, fixed $P$.

Let $\ell$ be the smallest multiple of $m$ at least $(1+\alpha)\sqrt g$.
Colour the indices $1,\ldots,\ell$ with $m$ colours, using each colour $\ell/m$ times, and denote the colour of $i$ by $c(i)$.
For independent uniform $t_1,\ldots,t_\ell\in G$, put
\[
 S_i=D_{c(i)}+t_i,\;
 A=\bigcup_{i=1}^\ell S_i,\;
 U=\bigcup_{i<j}(S_i\cap S_j).
\]
Call $(i,j)$ \emph{admissible} if $c(i)\ne c(j)$.
Each $i$ has $\ell-\ell/m$ admissible partners, and $S_i+\sigma S_j=G$ for every admissible pair.
Thus for each target we have $(1-1/m)\ell^2$ admissible ordered pairs of indices, even if some of the translates coincide.

Suppose first that $(i,j)$ and $(j,i)$ give the same ordered pair $(x,y)$.
Then $x,y\in S_i\cap S_j$, so $x+\sigma y\in U+\sigma U$.
We set these targets aside for the moment and define the event
\begin{equation}\label{eq:smallU}
 \mathcal E=\{|U|\le\ell^3\}.
\end{equation}
If $(x,y)$ occurs for two distinct admissible pairs of indices that are not reversals of one another, then $x$ or $y$ belongs to a translate with a third index.
To deal with the first entry, fix $z\in G$ and $i$, and call an index $j\ne i$ \emph{bad} for $(z,i)$ if there is a $k\notin\{i,j\}$ such that
\begin{equation}\label{eq:witness}
 z=x+\sigma y\ \text{ for some }\ x\in S_i\cap S_k,\;y\in S_j.
\end{equation}
We call such a $k$ a witness for $j$.

\begin{claim}\label{cl:bad}
With probability $1-o(1)$, $\mathcal E$ holds and every $(z,i)$ has at most eleven bad indices $j$.
\end{claim}

\begin{claimproof}{cl:bad}
For $i\ne j$, independence gives $\E|S_i\cap S_j|=|D_{c(i)}||D_{c(j)}|/N\le1+o(1)$.
Thus $\E|U|=O(\ell^2)$ and $\Prob(\mathcal E^c)=O(1/\ell)=o(1)$ by Markov's inequality, since $g\to\infty$.

A bad index may itself be a witness for another. We first make a deterministic observation for any realisation of the shifts.
If some $(z,i)$ has at least twelve bad indices, choose twelve of them and draw an arc from each $j$ to one of its witnesses $k(j)$.
Place every index other than $i$ independently in one of two parts with equal probability.
Each arc goes from the first part to the second with probability $1/4$, so some partition has at least three such arcs.
Take three such arcs. Their tails $j_1,j_2,j_3$ are distinct and disjoint from the heads $k_1,k_2,k_3$, which may repeat. Neither list contains $i$.

The preceding argument gives the existence of such a tuple whenever the bound of eleven fails.
We estimate the probability for a \emph{fixed} $z$ and a \emph{fixed} tuple $i,j_1,j_2,j_3,k_1,k_2,k_3$ satisfying these restrictions and then sum over all choices.
Expose $t_i$ and the shifts of the distinct heads, revealing each only once.
If any $S_i\cap S_{k_r}$ has more than $\ell^3$ elements, then $\mathcal E$ is impossible.
Otherwise each intersection gives at most $\ell^3$ candidates for $x$ in~\eqref{eq:witness}.
For each candidate, $y=\sigma(z-x)$ is now fixed and
\[
 \Prob(y\in S_{j_r}\mid\text{exposed shifts})
 =\frac{|D_{c(j_r)}|}{N}\le\frac{2}{\sqrt N}.
\]
For each $r$ the conditional probability that $k_r$ witnesses $j_r$ is therefore at most $2\ell^3/\sqrt N$ by the union bound.
Given the exposed shifts, these events depend on the three distinct unexposed shifts $t_{j_r}$ and are independent, even when heads coincide.
We bound the intersection of the three events with $\mathcal E$ by their intersection alone, without conditioning on $\mathcal E$. Thus
\[
 \Prob\bigl(\mathcal E\ \text{and } k_r\text{ witnesses }j_r\text{ for }r=1,2,3
        \mid\text{exposed shifts}\bigr)
 \le (2\ell^3/\sqrt N)^3 .
\]
The same bound holds when an exposed intersection has more than $\ell^3$ elements, since the left-hand side is then zero. We now average over the exposed shifts.

There are $N$ choices for $z$ and at most $\ell^7$ choices of indices.
Since $\ell=(1+\alpha)\sqrt g+O_m(1)=O((\log N)^2)$, the probability that $\mathcal E$ holds and some $(z,i)$ has at least twelve bad indices is at most
\[
 N\ell^7(2\ell^3/\sqrt N)^3=8\ell^{16}/\sqrt N=o(1).
\]
Together with the estimate for $\Prob(\mathcal E^c)$ this proves the claim.
\end{claimproof}

Fix shifts as in Claim~\ref{cl:bad}.
We apply the claim twice, once to each entry of a representation.

\begin{claim}\label{cl:distinct}
For every $z\notin U+\sigma U$,
\[
 r_{A+\sigma A}(z)\ge (1-1/m)\ell^2-22\ell.
\]
\end{claim}

\begin{claimproof}{cl:distinct}
Fix such a $z$.
For each $i$, discard the admissible pairs $(i,j)$ for which $j$ is bad for $(z,i)$.
Since $x+\sigma y=z$ is equivalent to $y+\sigma x=\sigma z$, we also discard, for each $j$, the pairs $(i,j)$ for which $i$ is bad for $(\sigma z,j)$.
By Claim~\ref{cl:bad} each step discards at most $11\ell$ pairs.

For every remaining $(i,j)$ choose a representation $z=x+\sigma y$ with $(x,y)\in S_i\times S_j$.
If $x$ belonged to $S_k$ for $k\notin\{i,j\}$, then $k$ would witness that $j$ is bad for $(z,i)$. The analogous argument for $y$ uses $(\sigma z,j)$. Thus neither entry belongs to a translate with a third index.
Any admissible pair giving $(x,y)$ must therefore use two distinct indices from $\{i,j\}$. The only alternative is $(j,i)$.
This would put both $x$ and $y$ in $S_i\cap S_j$, contrary to $z\notin U+\sigma U$.
The chosen representations are therefore distinct.
\end{claimproof}

By Claim~\ref{cl:distinct}, every $z\notin U+\sigma U$ has at least
\[
 (1-1/m)(1+\alpha)^2g-22\ell\ge g
\]
representations for large $g$, since the coefficient of $g$ exceeds one by~\eqref{eq:colours} and $\ell=O(\sqrt g)$.
It remains to cover $U+\sigma U$, which has at most $|U|^2\le\ell^6$ elements by~\eqref{eq:smallU}.
For each such $z$ choose $g$ distinct $x\in G$ and adjoin both $x$ and $\sigma(z-x)$ to $A$.
The $g$ resulting ordered pairs for this $z$ have distinct first entries, whether or not some of their entries were already in $A$.
For the enlarged set we have
\[
 \frac{|A|}{\sqrt{gN}}
 \le (1+o(1))\frac{\ell}{\sqrt g}+\frac{2\sqrt g\,\ell^6}{\sqrt N}
 \le 1+\alpha+o(1),
\]
since $\ell/\sqrt g=1+\alpha+O_m(g^{-1/2})$ and $\ell^7/\sqrt N=o(1)$.
Each main term is at least $\sqrt{gN}$. With $\alpha$ and $m$ fixed, the upper limit of $|A|/\sqrt{gN}$ is at most $1+\alpha<1+\delta$, contradicting our choice of sequence.
\end{proof}

\section{Open problems}\label{sec:conclusion}

We first consider the error term in Theorem~\ref{thm:cyclic}.

\begin{question}\label{qu:power}
Is there a constant $\beta>0$ such that $\Delta(C_n)=\sqrt n\,(1+O(n^{-\beta}))$?
More generally, can one obtain a relative error of $O_g(n^{-\beta})$ in Theorem~\ref{thm:cyclic} for fixed $g$?
\end{question}

For fixed $g$ and $u\asymp2^{k/2}$, the right-hand side of~\eqref{eq:cycbound} is $1+O(v^{-1}+k2^{-k/2})$ and $\log H=k^2\log 2+O(k)$.
The size of $H$ we can use depends on how closely we can approximate the positive root $t$ of $t^2+t+1=n/(gH)$ by a prime $v\le t$.
Indeed, if $H=n^{\theta+o(1)}$ with $0<\theta<1/2$ and $t-v\le t^{\lambda+o(1)}$ with $0\le\lambda<1$, then $v\sim t=n^{(1-\theta)/2+o(1)}$ and, for $b=g(v^2+v+1)$,
\[
 0\le\frac{n-bH}{b}
 =H\frac{(t-v)(t+v+1)}{v^2+v+1}
 \le n^{((3-\lambda)\theta-(1-\lambda))/2+o(1)}.
\]
Hence $\theta<(1-\lambda)/(3-\lambda)$ ensures $n-bH<b$ for large $n$, and $b/(gH)\to\infty$ since $\theta<1/2$.
The exponent $\lambda=21/40$ of Baker, Harman and Pintz \cite{BakerHarmanPintz2001} gives the threshold $19/99$ in Theorem~\ref{thm:cyclic}.
The bound $O(\sqrt t\log t)$ under the Riemann hypothesis \cite{Cramer1920} would give $1/5$, and Cram\'er's conjectural $O((\log t)^2)$ gap \cite{Cramer1936} would give $1/3$.

For fixed $g$ and almost all moduli, the short-interval theorem of Guth and Maynard \cite[Corollary~1.4]{GuthMaynard2026} raises the threshold to $13/43$.
The key to Corollary~\ref{cor:almostall} is to keep $H$ fixed throughout $[X,2X]$ and partition the moduli into intervals. For almost every interval a single prime $v$ serves all its moduli.

\begin{corollary}[Almost all moduli]\label{cor:almostall}
Fix an integer $g\ge1$ and $0<c<\tfrac12\sqrt{(13/43)\log 2}$.
As $X\to\infty$, for all but $o(X)$ integers $n\in[X,2X]$,
\[
 \eta_g(C_n)=\sqrt{gn}\bigl(1+O_{c,g}(e^{-c\sqrt{\log n}})\bigr).
\]
\end{corollary}

\begin{proof}
Since $(1-2/15)/(3-2/15)=13/43$, we can fix $\lambda$ just above $2/15$ and then $\theta$ so that
\[
 2/15<\lambda<0.99,\;
 \frac{4c^2}{\log 2}<\theta<\frac{1-\lambda}{3-\lambda}.
\]
Throughout $[X,2X]$ take $k=\lfloor\sqrt{\theta\log X/\log 2}\rfloor$ and choose a prime $u\in[2^{k/2},2^{k/2+1}]$ by Bertrand's postulate.
Put $q=u^2+u+1$, $H=q^k$ and $T=\sqrt{X/(gH)}$.
Then $\log H=\theta\log X+O(\sqrt{\log X})$ and $T=X^{(1-\theta)/2+o(1)}$.

Since $gH=o(X)$, for each integer $n\in[X,2X]$ there is a unique integer $j\ge0$ such that
\[
 gH(j^2+j+1)\le n<gH(j^2+3j+3).
\]
Since $j^2\le n/(gH)<(j+2)^2$, we have $T-2<j\le\sqrt2 T$.
These half-open intervals are consecutive, with integral endpoints and lengths $2gH(j+1)$. Thus each $j$ accounts for at most $2gH(j+1)$ moduli.

Put $y=\lfloor T^\lambda\rfloor$ and $Z=3T/4$. Since $y=o(T)$, we have $j-y\in[Z,2Z]$ for large $X$.
Fix $0<\varepsilon<\lambda-2/15$. Then $Z^{2/15+\varepsilon}\le y\le Z^{0.99}$.
By \cite[Corollary~1.4]{GuthMaynard2026}, for all but $o(Z)$ integers $x\in[Z,2Z]$ the interval $(x,x+y]$ contains $(1+o(1))y/\log x$ primes.
Here $y/\log x\to\infty$ uniformly for $Z\le x\le 2Z$. Since $j\mapsto j-y$ is injective, $(j-y,j]$ contains a prime for all but $o(T)$ indices $j$.
Since $gHT^2=X$, the exceptional indices account for $o(T)\cdot O(gHT)=o(X)$ moduli.

For each remaining $j$ take one such prime $v$ and put $b=g(v^2+v+1)$.
Since $v\asymp T$ and $1\le j+1-v\le y$, every corresponding $n$ satisfies
\[
 0\le\frac{n-bH}{b}
 <H\frac{(j+1-v)(j+v+2)}{v^2+v+1}
 \ll HT^{\lambda-1}
 =X^{((3-\lambda)\theta-(1-\lambda))/2+o(1)}=o(1).
\]
Also $b/(gH)\asymp T^2/H=X^{1-2\theta+o(1)}\to\infty$.
By Lemma~\ref{lem:borrow} we may translate the Singer basis modulo $q$ so that $s<q/2$ and hence $s^k\le H$.
Thus both conditions $0\le n-bH<b$ and $b\ge g(3+2s^k)$ hold for large $X$.
The counting bound and~\eqref{eq:cycbound} now give, uniformly in the remaining moduli,
\[
 0\le\frac{\eta_g(C_n)}{\sqrt{gn}}-1
 \ll T^{-1}+k2^{-k/2}
 \ll_{c,g} e^{-c\sqrt{\log n}}.
\]
Indeed, $T^{-1}$ decays as a power of $X$ and $(k/2)\log 2=\tfrac12\sqrt{\theta\log 2}\sqrt{\log n}+O(1)$ for $X\le n\le2X$.
The strict inequality $\tfrac12\sqrt{\theta\log 2}>c$ absorbs the factor $k$.
\end{proof}

For Singer sets, a bound $s/q\le1/2-\delta$ in Lemma~\ref{lem:borrow} with an absolute $\delta>0$ would also improve the error term.
If we treat adjacent borrow values as independent, we expect a proportion $\int_0^1 2x(1-x)\,dx=1/3$ of changes.
Can we always multiply a Singer difference set modulo $q=u^2+u+1$ by a unit and translate it to obtain $s/q\le1/3+o(1)$ as $u\to\infty$?

In Proposition~\ref{prop:vectors}, giving each batch its own two-dimensional factor uses $O(q^3\log q)$ dimensions over $\F_p$.
Can several batches share a plane while preserving~\eqref{eq:planes}?

\begin{question}\label{qu:vector}
For fixed $p$ and $g$, can the relative error in the estimate for $\eta_g(\F_p^d)$ be bounded by $O(p^{-\delta d})$ for some $\delta>0$ in both parities of $d$?
For general finite abelian groups, can one give an explicit rate in Theorem~\ref{thm:difference} in terms of $|G|$ alone?
\end{question}

\begin{question}\label{qu:sums}
Does~\eqref{eq:sums} hold uniformly for $1\le g\le |G|$ over all finite abelian groups $G$?
\end{question}

For cyclic groups and fixed $g$ the estimate follows from Jia and Shen \cite{JiaShen2026}.
For $g/\log |G|\to\infty$, Remark~\ref{rem:largeg} applies to every finite abelian group.
In Section~\ref{sec:groups} the bounded exponent assumption supplies both a system for sums in the kernel and quotients $\F_p^s$ of arbitrarily large dimension over a fixed field along a subsequence.
The translation argument of Section~\ref{sec:uniform} requires only a system of multiplicity one.

For nonabelian groups we define $\Delta(G)$ using quotients $xy^{-1}$.
For the dihedral group $D_{2n}$ of order $2n$, Banakh and Gavrylkiv \cite[Theorem~2]{BanakhGavrylkiv2019Dihedral} proved
\[
 2\sqrt n\le\Delta(D_{2n})\le2\Delta(C_n).
\]
Indeed, if a basis contains $a$ rotations and $b$ reflections, only the $2ab$ mixed pairs can represent reflections.
Since every reflection is its own inverse, each mixed pair and its reversal have the same quotient. It follows that $2ab\ge2n$ and $a+b\ge2\sqrt n$.
Conversely, if $A$ is a difference basis of the rotation subgroup and $s$ is a reflection, then $A\cup sA$ also covers all reflections by the quotients $(sx)y^{-1}$ with $x,y\in A$.
Theorem~\ref{thm:cyclic} therefore gives $\Delta(D_{2n})\sim2\sqrt n$.
For odd $n$ the group has $n$ involutions, so the parity count alone gives $(a+b)(a+b-1)\ge(2n-1)+n$, a lower bound of only $\sqrt{3n}$ to leading order.
It is natural to ask what happens in the absence of involutions.

\begin{question}\label{qu:odd}
Is $\Delta(G)\sim\sqrt{|G|}$ as $|G|\to\infty$ through finite groups of odd order?
\end{question}

\begingroup\small
\paragraph{Funding.}
The research of Shitao Li was supported by the National Natural Science Foundation of China under Grant Nos. 12526612 and 126011020. The research of Yang Li was supported by the Nanyang Technological University Research under Grant 04INS000047C230GRT01. The research of Gaojun Luo was supported by the National Natural Science Foundation of China under Grant 12401690.

\paragraph{Use of AI tools.}
ChatGPT (OpenAI) assisted with language editing, reference checks and the review of the proofs.
It also helped derive the quantitative estimates in Sections~\ref{sec:cyclic} and~\ref{sec:vectors}, simplify the coset construction in Sections~\ref{sec:vectors} and~\ref{sec:groups}, and adapt the argument in Section~\ref{sec:uniform} to sums while simplifying the count of repeated representations.
It also assisted with the application to permutation groups in Section~\ref{sec:intro} and the estimate for almost all moduli in Section~\ref{sec:conclusion}.

\par\endgroup

\end{document}